\documentclass[12pt]{amsart}

\makeatletter\def\@defaultbiblabelstyle#1{[#1]}\makeatother
\usepackage[margin=1.25in]{geometry}

\usepackage{amsmath, amsthm, amssymb, amsfonts, mathrsfs, tikz-cd, stmaryrd}
\usetikzlibrary{arrows.meta}
\usepackage{graphicx,enumitem, makecell, longtable, pdflscape, capt-of}
\usepackage[colorlinks=true, allcolors=blue]{hyperref}

\newcommand{\F}{\mathbb{F}}
\newcommand{\mbf}[1]{\mathbf{#1}}
\newcommand{\mc}[1]{\mathcal{#1}}
\newcommand{\mr}[1]{\mathrm{#1}}
\newcommand{\gen}[1]{\langle {#1} \rangle}

\newcommand{\q}[1]{\overline{#1}}
\newcommand{\nrm}{\trianglelefteq}
\newcommand{\Irr}[1]{\mathrm{Irr}(#1)}
\newcommand{\Norm}[2]{\mathbf{N}_{#1}(#2)}
\newcommand{\Cen}[2]{\mathbf{C}_{#1}(#2)}
\newcommand{\Zen}[1]{\mathbf{Z}(#1)}
\newcommand{\psl}[2]{\mr{PSL}_{#1}(#2)}
\renewcommand{\sl}[2]{\mr{SL}_{#1}(#2)}
\newcommand{\til}[1]{\widetilde{#1}}

\newcommand{\ppd}[1]{\mathrm{ppd}(#1)}
\newcolumntype{P}[1]{>{\centering\arraybackslash}p{#1}}
\theoremstyle{definition}
\newtheorem{theorem}{Theorem}[section]
\newtheorem{remark}[theorem]{Remark}

\newtheorem{lemma}[theorem]{Lemma}
\newtheorem{proposition}[theorem]{Proposition}

\newtheorem{example}[theorem]{Example}
\newtheorem{definition}[theorem]{Definition}
\newtheorem{introthm}{Theorem}

\newtheorem{introcor}[introthm]{Corollary}
\newtheorem{introquestion}[introthm]{Question}

\makeatletter
\def\l@subsection{\@tocline{2}{0pt}{25pt}{5pc}{}}
\makeatother

\title[Relative degrees not divisible by 4]{Characters of relative degree\\ not divisible by 4 over normal subgroups}
\author{Christopher A. Schroeder}
\address{HUN-REN Alfr\'ed R\'enyi Institute of Mathematics, Re\'altanoda utca 13-15, H-1053 Budapest, Hungary}
\email{schroeder.chris@renyi.hu}
\date{\today}

\begin{document}

\begin{abstract}
Navarro and Tiep's proof of Brauer's Height Zero Conjecture for $2$-blocks of maximal defect uses the deep character-theoretic fact, due to Higgs and Moret\'o, that if the irreducible characters of a finite group lying over an invariant irreducible character of a normal subgroup all have odd relative degree, then the factor group is solvable. We prove the analogue for relative degrees not divisible by~$4$. In this case, the factor group modulo its solvable radical is trivial or isomorphic to $\mr{A}_6$, $\mr{A}_7$ or~$\mr{M}_{10}$, and the Sylow $2$-subgroups of the factor group have derived length at most~$3$. This bound is relevant to $2$-blocks whose characters have height at most~one.
\end{abstract}

\maketitle


\section{Introduction}

Brauer's Height Zero Conjecture asserts that all irreducible characters in a $p$-block of a finite group have height zero if and only if its defect groups are abelian~\cite{br56}. Its proof, resting on the classification of finite simple groups, is a landmark of the representation theory of finite groups and took the efforts of many mathematicians. Kessar and Malle proved that blocks with abelian defect groups have only characters of height zero~\cite{km13}, and Malle, Navarro, Schaeffer Fry and Tiep recently completed the proof of the converse~\cite{mnsft24}. The case of $2$-blocks of maximal defect, due to Navarro and Tiep \cite{na12}, uses a statement about characters over normal subgroups. If $N$ is a normal subgroup of a finite group $G$ and an irreducible character $\chi$ of $G$ lies over an irreducible character $\theta$ of $N$, then $\theta(1)$ divides $\chi(1)$, and $\chi(1)/\theta(1)$ is the \emph{relative degree} of $\chi$. Higgs and Moret{\'o} proved that if $\theta$ is $G$-invariant and all of these relative degrees are odd, then $G/N$ is solvable \cite{hi98,mo06}; its Sylow $2$-subgroups are then abelian by a theorem of Gluck and Wolf \cite{gw84}. Navarro and Tiep extended the latter to all primes~\cite{na13}, removing the main obstacle to the reduction of the Brauer Height Zero Conjecture to simple groups~\cite{ns14}.

We treat relative degrees not divisible by $4$.

\begin{introthm}\label{t:main}
Let $N$ be a normal subgroup of a finite group $G$, and let $\theta$ be a $G$-invariant irreducible character of $N$. If $\chi(1)/\theta(1)$ is not divisible by $4$ for every irreducible character $\chi$ of $G$ lying over $\theta$, then the quotient of $G/N$ by its solvable radical is trivial or isomorphic to $\mr{A}_6$, $\mr{A}_7$ or $\mr{M}_{10}$.
\end{introthm}

For $N=1$, this is due to Lewis, and then the group is solvable or the direct product of $\mr{A}_7$ and a solvable group \cite{Le07}; in general, $G/N$ need not split as a direct product (Example~\ref{ex:sharp}).

Gluck and Wolf bounded the derived length of the Sylow $p$-subgroups of a solvable quotient $G/N$ by $2e+1$ if $p^{e+1}$ divides none of the relative degrees \cite[Theorem~C]{gw84}. Combined with this, Theorem~\ref{t:main} gives the case $p=2$, $e=1$ in general.

\begin{introcor}\label{c:GW}
Let $N$ be a normal subgroup of a finite group $G$, and let $\theta$ be an irreducible character of $N$. If the relative degree of every irreducible character of $G$ lying over $\theta$ is not divisible by $4$, then the Sylow $2$-subgroups of $G/N$ have derived length at most $3$.
\end{introcor}

For $p$-solvable groups, Gluck and Wolf also bounded the derived length of the defect groups of a $p$-block whose characters have height at most $e$ by $2e+1$ \cite[Theorem~D]{gw84}, and Moret\'o conjectured a bound in terms of the heights for all finite groups \cite{mo04}; see \cite{coss25} for recent progress. Corollary~\ref{c:GW} suggests the following analogue of Brauer's conjecture for height one.

\begin{introquestion}\label{q:height}
Let $B$ be a $2$-block of a finite group with defect group $D$. If every irreducible character in $B$ has height at most $1$, is $D$ of derived length at most $3$?
\end{introquestion}

The bound $3$ in Corollary~\ref{c:GW} is attained, and so would be the bound in Question~\ref{q:height}: for the group $2^4{:}3{\cdot}\mr{A}_6$ and a faithful character of its center, no relative degree is divisible by $4$, and the corresponding $2$-blocks have maximal defect, heights at most~$1$ and defect groups of derived length $3$ (Example~\ref{ex:sharp}).

Higgs reduced the case of odd relative degrees to quasisimple groups \cite{hi98} using results proved with exact sequences in cohomology \cite{hi89}, and Moret\'o completed the analysis of quasisimple groups \cite{mo06}. Our reduction, which uses their theorem, is character theoretic instead: it rests on the Glauberman correspondence and a character triple isomorphism of Dade. We then study affine actions of simple groups on characters. The methods developed here may also be useful for studying other primes and heights.

The proof passes through the classification of finite simple groups twice. In Section~\ref{s:simple}, we treat the case where $G/N$ is almost simple, using Deligne--Lusztig theory for groups of Lie type as in \cite{na13}. In Section~\ref{s:reduction}, we show that a minimal counterexample yields a simple group acting, with restricted point stabilizers, on an affine space of characters over the character group of a chief factor (Section~\ref{s:affine}). Since the Sylow 2-subgroups of this simple group have derived length at most 3, it is one of finitely many alternating and sporadic groups, or a group of Lie type of bounded rank. In Section~\ref{s:topquotient}, we show by group theory alone that such affine actions exist only for $\psl{2}{q}$ with $q \equiv 5 \; (8)$. Section~\ref{s:proofA} eliminates these groups by character theory, and we prove Theorem~\ref{t:main} and Corollary~\ref{c:GW}. 

\section{Relative degrees for almost simple groups}\label{s:simple}

A \emph{character triple} $(G,Z,\theta)$ consists of a finite group $G$, a normal subgroup $Z$ and a $G$-invariant character $\theta \in \Irr{Z}$, and $\Irr{G|\theta}$ is the set of irreducible characters of $G$ lying over $\theta$. In this section, we prove the following special case of Theorem~\ref{t:main}, together with a converse.

\begin{theorem}\label{t:simple}
Let $H$ be a nonabelian almost simple group. There is a character triple $(G,Z,\theta)$ with $G/Z \cong H$ such that $\chi(1)/\theta(1)$ is not divisible by $4$ for all \mbox{$\chi \in \Irr{G|\theta}$} if and only if $H$ is isomorphic to $\mr{A}_6$, $\mr{A}_7$ or $\mr{M}_{10}$.
\end{theorem}

The ``if'' direction is a check of character tables, which we give at the end of this section, and we prove the ``only if'' direction in a series of propositions.

Two character triples $(G,Z,\theta)$ and $(\Gamma,A,\lambda)$ are \emph{isomorphic} if $G/Z \cong \Gamma/A$ and there is a bijection $\Irr{G|\theta} \to \Irr{\Gamma|\lambda}$ with the properties of \cite[Definition~11.23]{is76}. Such a bijection preserves relative degrees \cite[Lemma~11.24]{is76}. We use isomorphisms of character triples through the following lemma, which we apply here and in Section~\ref{s:reduction}.

\begin{lemma}\label{p:simple-reduce}
Let $(G,Z,\theta)$ be a character triple, and let $\hat{H}$ be a Schur cover of $G/Z$. Then $(G,Z,\theta)$ is isomorphic to a triple $(\Gamma,A,\lambda)$, where $\Gamma$ is a quotient of $\hat{H}$, $A$ is cyclic and central in $\Gamma$ with $\Gamma/A \cong G/Z$, and $\lambda$ is faithful.
\end{lemma}

\begin{proof}
Since $\hat{H}$ has the projective lifting property for $G/Z$, $(G,Z,\theta)$ is isomorphic to a triple $(\hat{H},B,\mu)$, where $B$ is the kernel of $\hat{H} \to G/Z$, which is central, and $\mu \in \Irr{B}$ \cite[Theorem~11.28]{is76}. This triple is isomorphic to $(\hat{H}/\ker\mu, B/\ker\mu, \mu)$ \cite[Lemma~11.26]{is76}, in which $\mu$ is faithful, so $B/\ker\mu$ is cyclic.
\end{proof}


In Propositions~\ref{p:simple-alternating}--\ref{p:simple-lie-even-char}, we fix a character triple $(G,Z,\theta)$ such that the relative degrees are not divisible by $4$, and we assume that $G/Z$ is a nonabelian finite simple group. By Lemma~\ref{p:simple-reduce}, we may assume that $G$ is a quotient of a Schur cover of $G/Z$, that $Z$ is cyclic and central, and that $\theta$ is faithful; note that $\theta(1)=1$. We prove that $G/Z$ is isomorphic to $\mr{A}_6 \cong \psl{2}{9}$ or $\mr{A}_7$. If $Z=1$, then $G \cong \mr{A}_7$ by the result of Lewis~\cite{Le07}, so in the proofs we assume that $Z>1$; then only $\mr{A}_6$ occurs, from $3.\mr{A}_6$. We begin with the alternating groups.

\begin{proposition}\label{p:simple-alternating}
If $G/Z$ is isomorphic to a simple alternating group $\mr{A}_n$ with $n \ge 5$, then $n=6$ or $n=7$.
\end{proposition}

\begin{proof}
First assume that $n \ge 8$, so $G \cong 2.\mr{A}_n$ and $\theta$ is faithful. By Clifford's theorem, a faithful irreducible character of $2.\mr{S}_n$ either restricts irreducibly to the normal subgroup $2.\mr{A}_n$ of index $2$, or is the sum of two faithful irreducible characters of $2.\mr{A}_n$ of equal degree. Hence, it is enough to find a faithful irreducible character of $2.\mr{S}_n$ of degree divisible by~$8$. The basic spin character of $2.\mr{S}_n$ \cite[Chapter~6]{hu92} has degree $2^{\lfloor (n-1)/2 \rfloor}$, which is divisible by $8$. 

To finish, assume $5 \le n \le 7$. We examine the character tables of (every quotient of) the Schur covers $2.\mr{A}_5$, $6.\mr{A}_6$ and $6.\mr{A}_7$ in the character table library \textsf{CTblLib}~\cite{ctbllib} of GAP~\cite{GAP4} to find relative degrees divisible by~$4$ over every faithful linear character of~$\Zen{G}$, unless $G \cong 3.\mr{A}_6$. Thus $n=6$ if $Z>1$, and $n=7$ occurs only for $Z=1$, by Lewis's theorem.
\end{proof}

Next we address the sporadic simple groups and the Tits group ${}^2\mr{F}_4(2)'$.

\begin{proposition}\label{p:simple-sporadic}
The quotient $G/Z$ is not isomorphic to a sporadic simple group or the Tits group ${}^2\mr{F}_4(2)'$.
\end{proposition}

\begin{proof}
This follows by examining the character tables of the Schur covers of the sporadic simple groups in the character table library \textsf{CTblLib}~\cite{ctbllib} of GAP~\cite{GAP4}. The Tits group ${}^2\mr{F}_4(2)'$ has trivial Schur multiplier, so $Z=1$, which we have excluded.
\end{proof}

Now we turn to the groups of Lie type, following \cite{mt11}. With finitely many exceptions, the Schur cover of a finite simple group of Lie type is $\mc{G}^F$, where $\mc{G}$ is a simple, simply-connected algebraic group in characteristic $p$ and $F$ is a Steinberg endomorphism \cite[Remark 24.19]{mt11}. We first treat the exceptions, whose Schur multipliers are called nongeneric.

\begin{proposition}\label{p:simple-nongeneric}
The quotient $G/Z$ is not isomorphic to a finite simple group of Lie type with nongeneric Schur multiplier.
\end{proposition}

\begin{proof}
The nongeneric Schur multipliers of the finite simple groups of Lie type are listed in \cite[Table~24.3]{mt11}. The claim follows by examining the character tables of these covers in \textsf{CTblLib}~\cite{ctbllib}.
\end{proof}

We now treat the groups of Lie type with generic Schur multiplier, so the Schur cover of $G/Z$ is $L=\mc{G}^F$ as above. Let $(\mc{G}^*,F^*)$ be dual to $(\mc{G},F)$ \cite[Definition~13.10]{dm91}, and let $L^*=(\mc{G}^*)^{F^*}$. Following Navarro and Tiep \cite[Section~4]{na13}, we find irreducible characters of $L$ of degree divisible by $4$ with prescribed kernel on $\Zen{L}$. These are Deligne--Lusztig characters in odd characteristic and characters in Lusztig series $\mc{E}(L,(s))$, for semisimple $s \in L^*$, in even characteristic \cite{dm91,gm20}. A semisimple element is strongly regular if its centralizer is a maximal torus. The following lemma is a simplified version of \cite[Lemma~4.10]{na13}.

\begin{lemma}\label{l:twotori}
Assume that $G/Z$ is a finite simple group of Lie type in odd characteristic $p \neq 2$ with generic Schur cover $L = \mc{G}^F$, so $L/\Zen{L} \cong G/Z$ and $G \cong L/A$ for some $A \le \Zen{L}$. To prove there exists $\chi \in \Irr{G|\theta}$ with relative degree divisible by~4, it suffices to find a prime~$r$ and an $F^*$-stable maximal torus $\mc{T}^*$ of $\mc{G}^*$ such that 
\begin{enumerate}[nolistsep,label=\textup{\arabic*)}]
    \item $r$ is coprime to $|\Zen{L}|$, 
    \item $r$ divides $|(\mc{T}^*)^{F^*}|$,
    \item any element of order $r$ in $(\mc{T}^*)^{F^*}$ is strongly regular, and
    \item $|L|/|(\mc{T}^*)^{F^*}|$ is divisible by 4.
\end{enumerate}
\end{lemma}

\begin{proof}
By the proof of \cite[Lemma~4.10]{na13}, conditions 1)--3) give an irreducible character $\chi = \pm R_{\mc{T},\phi} \in \Irr{G|\theta}$, where $\mc{T}$ is an $F$-stable maximal torus of $\mc{G}$ dual to $\mc{T}^*$ and $\phi \in \Irr{\mc{T}^F}$, with $\chi(1) = |L|_{p'}/|(\mc{T}^*)^{F^*}|$. Since $p$ is odd, 4) gives $4 \mid \chi(1)$.
\end{proof}

Now we can eliminate the generic Schur covers of the finite simple groups of Lie type in odd characteristic.

\begin{table}[t]
\begin{tabular}{ P{0.25 \textwidth} P{0.15 \textwidth}  P{0.25 \textwidth} } \hline

$L$ 
& $r=\ppd{\_}$ 
& $|(\mc{T}^*)^{F^*}|$  \\ \hline

$\mr{SL}_n(q)$, $n \ge 3$
& $nf$ 
& $(q^n-1)/(q-1)$ \\[0.1cm]

$\mr{SU}_n(q)$, $n \ge 4$ even 
& $2(n-1)f$ 
& $q^{n-1}+1$ \\[0.1cm]

$\mr{SU}_n(q)$, $n \ge 3$ odd
& $2nf$ 
& $(q^n+1)/(q+1)$ \\[0.1cm]

\makecell{$\mr{Sp}_{2n}(q)$,  $\mr{Spin}_{2n+1}(q)$ \\ $n \ge 2$}
& $2nf$
& $q^n+1$ \\[0.1cm]

$\mr{Spin}_{2n}^+(q)$, $n \ge 4$
& $2(n-1)f$
& $(q^{n-1}+1)(q+1)$ \\[0.1cm]

$\mr{Spin}_{2n}^-(q)$, $n \ge 4$
& $2nf$
& $q^n+1$ \\[0.1cm]

$\mr{E}_6(q)$
& $9f$
& $\Phi_9(q)$ \\[0.1cm]

${}^2 \mr{E}_6(q)$
& $18f$
& $\Phi_{18}(q)$ \\[0.1cm]

$\mr{E}_7(q)$
& $18f$
& $\Phi_{18}(q)\Phi_2(q)$ \\
\end{tabular}
\caption{Primes $r$ and tori satisfying the conditions of Lemma~\ref{l:twotori}, for $q=p^f$ odd. Here $\Phi_k(q)$ is the $k^{th}$ cyclotomic polynomial evaluated at $q$. For the strongly regular elements and their centralizers, see \cite[Proposition~4.11]{na13} and \cite[Lemmas~2.3 and~2.4, Remark~2.5]{mo08} and their proofs. Condition~4) follows from the order formulas in \cite[Table~24.1]{mt11}.} \label{t:strongreg}
\end{table}

\begin{proposition}\label{p:simple-lie-odd-char}
If $G/Z$ is isomorphic to a finite simple group of Lie type in odd characteristic, then $G/Z \cong \psl{2}{9}$.
\end{proposition}

\begin{proof}
First assume that $G/Z \cong \psl{2}{q}$ with $q$ odd. Since $\mr{PSL}_2(3)$ is solvable and we already addressed $\mr{PSL}_2(5) \cong \mr{A}_5$, we may assume $q > 5$. Since $\mr{PSL}_2(9) \cong \mr{A}_6$ was treated in Proposition~\ref{p:simple-alternating}, where the only relative degrees not divisible by $4$ occur over a faithful character of the center of $3.\mr{A}_6$, we may assume that $q \neq 9$. Then $G \cong \mr{SL}_2(q)$, the generic Schur cover of $\mr{PSL}_2(q)$. By its generic character table for $q$ odd~\cite{dornhoff}, $G$ has faithful irreducible characters of degree $q \pm 1$, at least one of which is divisible by 4. 

Now we may assume that $G$ is a quotient of the generic Schur cover $L$ of $G/Z$. Since $Z>1$, we need only consider $L$ with nontrivial center. Table~\ref{t:strongreg} lists these groups, each with a prime $r$ and a torus satisfying the conditions of Lemma~\ref{l:twotori}. Here $\ppd{m}$ denotes a primitive prime divisor of $p^m-1$, which exists for $m>2$ since $p$ is odd~\cite{zs92}. For example, let $L=\mr{SL}_n(q)$ with $n \ge 3$, so that $L^*=\mr{PGL}_n(q)$ \cite[pg.~120]{ca93}, and take $r=\ppd{nf}$. Then $r$ divides $(q^n-1)/(q-1)$ but not $q-1$, so $r$ is coprime to $|\Zen{L}|=(n,q-1)$. Elements of order $r$ in $L^*$ are strongly regular with centralizer of order $(q^n-1)/(q-1)$ \cite[Lemma~2.4]{mo08}. Finally, $|L|/|(\mc{T}^*)^{F^*}| = q^{n(n-1)/2}(q-1)(q^2-1)\cdots(q^{n-1}-1)$ is divisible by $4$. The other rows are verified in the same way, as in \cite[Proposition~4.11]{na13}.
\end{proof}

In even characteristic, we use characters in the Lusztig series $\mc{E}(L,(s))$ that correspond to a Steinberg character of $\Cen{L^*}{s}$. The following criterion is extracted from the proof of \cite[Proposition~4.9]{na13}.

\begin{lemma}\label{thm:even-char}
Assume that $G/Z$ is a finite simple group of Lie type in characteristic~$2$ with generic Schur cover $L = \mc{G}^F$, so $L/\Zen{L} \cong G/Z$ and $G \cong L/A$ for some \mbox{$A \le \Zen{L}$}. Suppose there is a semisimple $s \in L^*$ with $[L^*:\gen{s,(L^*)'}]=|A|$ and $4$ dividing~$|\Cen{L^*}{s}|$. Then some $\chi \in \Irr{G|\theta}$ has degree divisible by $4$.
\end{lemma}

\begin{proof}
If $\Zen{L}$ is not cyclic, then $L=\mr{Spin}^+_{4n}(q)$, whose center is trivial for $q$ even. So $\Zen{L}$ is cyclic. Moreover, $\Zen{L} \cong L^*/(L^*)'$ by \cite[Remark~4.6]{na13}: the exceptions listed there in characteristic $2$ have trivial center, apart from $\mr{SU}_3(2)$, whose quotient by its center is not simple. By the argument of \cite[Proposition~4.9(i)]{na13}, the character \mbox{$\chi \in \mc{E}(L,(s))$} corresponding to a Steinberg character of $\Cen{L^*}{s}$ satisfies \mbox{$\chi(1)_2=|\Cen{L^*}{s}|_2$}, so $4$ divides $\chi(1)$. By \cite[Proposition~4.5(ii)]{na13}, $\ker(\chi) \cap \Zen{L}$ is cyclic of order $[L^*:\gen{s,(L^*)'}]=|A|$, so it equals $A$. Thus, $\chi$ is a character of $G=L/A$ that is faithful on $\Zen{G}$, and a Galois conjugate of $\chi$ of the same degree lies over $\theta$ (see the proof of \cite[Lemma~4.8]{na13}).
\end{proof}

\begin{proposition}\label{p:simple-lie-even-char} 
The quotient $G/Z$ is not isomorphic to a finite simple group of Lie type in even characteristic.
\end{proposition}

\begin{proof}
By what we have already shown, we may assume that $G$ is a quotient of the generic Schur cover $L$ of $G/Z$ and that $\Zen{L} \neq 1$. For $\epsilon = \pm$, we write $\mr{SL}^\epsilon_n$, $\mr{GL}^\epsilon_n$ and $\mr{PGL}^\epsilon_n$ for $\mr{SL}_n$, $\mr{GL}_n$ and $\mr{PGL}_n$ if $\epsilon=+$, and for $\mr{SU}_n$, $\mr{GU}_n$ and $\mr{PGU}_n$ if $\epsilon=-$; similarly, $\mr{E}^\epsilon_6$ denotes $\mr{E}_6$ or ${}^2\mr{E}_6$. Since $q$ is even, the only such $L$ are $\mr{E}^\epsilon_{6,sc}(q)$ with $3 \mid q-\epsilon$ and $\mr{SL}^\epsilon_n(q)$ with $(n,q-\epsilon)>1$.

First let $L=\mr{E}^\epsilon_{6,sc}(q)$ with $3 \mid q-\epsilon$. Then $\Zen{L}$ has order $3$, so $A=1$ since $\Zen{G} \neq 1$. By \cite{lb}, the dual group $L^*=\mr{E}^\epsilon_{6,ad}(q)$ contains a semisimple element $s$ of order $3$ not in $(L^*)'$ whose centralizer is of type $A^\epsilon_2(q^3).3$, with order divisible by $q^9$. Since $|L^*/(L^*)'|=3$, we have $[L^*:\gen{s,(L^*)'}]=1=|A|$, and $4$ divides $|\Cen{L^*}{s}|$, so Lemma~\ref{thm:even-char} applies.

Now let $L=\mr{SL}^\epsilon_n(q)$, so that $L^*=\mr{PGL}^\epsilon_n(q)$ \cite[pg.~120]{ca93}. We may assume that $n \ge 3$, since $\mr{SL}_2(q) \cong \mr{SU}_2(q)$ has trivial center for $q$ even, and that $(n,q,\epsilon) \neq (3,2,-)$, since $\mr{PSU}_3(2)$ is not simple. Let $C \le \F_{q^2}^\times$ be the cyclic subgroup of order $q-\epsilon$. The determinant induces an isomorphism from $L^*/(L^*)'$ onto $C/C^n$, a cyclic group of order $e=(n,q-\epsilon)=|\Zen{L}|$. Choose $\mu \in C$ whose image in $C/C^n$ has order $e/|A|$, and let $s \in L^*$ be the image of $\mr{diag}(\mu,1,\dots,1) \in \mr{GL}^\epsilon_n(q)$, written with respect to an orthonormal basis for the hermitian form if $\epsilon=-$, under the natural map $\mr{GL}^\epsilon_n(q) \to \mr{PGL}^\epsilon_n(q) = L^*$. Then $s$ is semisimple, since $|C|$ is odd, and \mbox{$[L^*:\gen{s,(L^*)'}]=|A|$}. Moreover, $\Cen{L^*}{s}$ contains the image of \mbox{$\{\mr{diag}(1,B) \mid B \in \mr{GL}^\epsilon_{n-1}(q)\}$}, which is isomorphic to $\mr{GL}^\epsilon_{n-1}(q)$ since it meets the scalar matrices trivially. Hence $|\Cen{L^*}{s}|$ is divisible by $q^{(n-1)(n-2)/2}$, which is divisible by $4$ unless $(n,q)=(3,2)$. This case does not arise: $\Zen{\mr{SL}_3(2)}=1$, and $(3,2,-)$ was excluded above. So Lemma~\ref{thm:even-char} applies.
\end{proof}

We can now prove Theorem~\ref{t:simple}.

\vspace{1em}

\textit{Proof of Theorem~\ref{t:simple}.} For the ``if'' direction, the character tables in \cite{atlas85} show that no relative degree is divisible by $4$ for $(\mr{A}_7,1,1)$ and for $(3{\cdot}\mr{A}_6,Z,\theta)$ and $(3{\cdot}\mr{M}_{10},Z,\theta)$, where $Z$ is the center and $\theta$ is faithful. For the ``only if'' direction, let $(G,Z,\theta)$ be a character triple such that $G/Z \cong H$ and $\chi(1)/\theta(1)$ is not divisible by $4$ for all $\chi \in \Irr{G|\theta}$. Let $N/Z$ be the simple socle of $G/Z$. By Clifford's theorem, the relative degrees of $\chi \in \Irr{N|\theta}$ are not divisible by $4$ since $N \nrm G$. By the classification of finite simple groups and Propositions~\ref{p:simple-alternating}, \ref{p:simple-sporadic}, \ref{p:simple-nongeneric}, \ref{p:simple-lie-odd-char} and \ref{p:simple-lie-even-char}, applied to the triple $(N,Z,\theta)$, we must have $N/Z \cong \mr{A}_6$ or $\mr{A}_7$. To finish, assume that $G/Z$ is a proper extension of $N/Z$ by automorphisms. If $N/Z \cong \mr{A}_7$, then $G/Z \cong \mr{S}_7$ with Schur multiplier $2$. If $N/Z \cong \mr{A}_6$, then $G/Z$ is isomorphic to $\mr{S}_6$ or $\mr{PGL}_2(9)$, each with Schur multiplier $2$, to $\mr{M}_{10}$, with Schur multiplier~$3$, or to $\mr{Aut}(\mr{A}_6)$. If $G/Z$ is $\mr{S}_6$, $\mr{PGL}_2(9)$, $\mr{M}_{10}$ or $\mr{S}_7$, then by Lemma~\ref{p:simple-reduce}, we may assume that $G$ is a quotient of a Schur cover $\hat{H}$ of $G/Z$, namely $2.\mr{S}_6$, $2.\mr{PGL}_2(9)$, $3.\mr{M}_{10}$ or $2.\mr{S}_7$, so that $\Irr{G|\theta}$ is $\Irr{\hat{H}|\lambda}$ for a linear character $\lambda$ of $\Zen{\hat{H}}$. The character tables of these covers in \textsf{CTblLib}~\cite{ctbllib} give a relative degree divisible by $4$ over every $\lambda$, except over faithful $\lambda$ for $3.\mr{M}_{10}$. Finally, if $G/Z \cong \mr{Aut}(\mr{A}_6)$, then the normal subgroup $M$ with $M/Z \cong \mr{S}_6$ has some $\psi \in \Irr{M|\theta}$ with $4 \mid \psi(1)/\theta(1)$, and so does every $\chi \in \Irr{G|\psi}$. Hence, $H \cong G/Z$ is isomorphic to $\mr{A}_6$, $\mr{A}_7$ or $\mr{M}_{10}$.
\qed

\section{Affine actions}\label{s:affine}

In this section, we isolate the group-theoretic structure that arises from a minimal counterexample to Theorem~\ref{t:main}. Throughout, $X$ is a finite group, $r$ is a prime and $\Lambda$ is an elementary abelian $r$-group, written additively, on which $X$ acts by automorphisms; that is, $\Lambda$ is an $\F_rX$-module. We write all actions on the right; the action of $X$ is written exponentially.

\begin{definition}\label{d:affine}
An \emph{affine $X$-set over $\Lambda$} is a finite set $\Omega$ together with actions of $X$ and of $\Lambda$ on $\Omega$, written $\omega \mapsto \omega^x$ and $\omega \mapsto \omega\lambda$, such that $\Lambda$ acts regularly on $\Omega$ and
\begin{align*}
    (\omega\lambda)^x = \omega^x \lambda^x \qquad \text{for all } \omega \in \Omega,\ \lambda \in \Lambda \text{ and } x \in X.
\end{align*}
Thus, $(\omega\lambda)\mu = \omega(\lambda+\mu)$ for $\lambda,\mu \in \Lambda$, and $0 \in \Lambda$ acts trivially. For $\omega \in \Omega$, we write $X_\omega$ for the stabilizer of $\omega$ in $X$.
\end{definition}

In our application, $\Omega$ is a set of irreducible characters and $\Lambda$ is a group of linear characters acting by multiplication, so that the addition of $\Lambda$ is the multiplication of characters (\hyperref[step:4]{Step~4} in the proof of Theorem~\ref{t:reduction}). We record the properties of affine sets that we need.

\begin{lemma}\label{l:affine}
Let $\Omega$ be an affine $X$-set over $\Lambda$.
\begin{enumerate}[label=(\alph*)]
    \item The orbit sizes $[X:X_\omega]$ of $X$ on $\Omega$ sum to $|\Omega| = |\Lambda|$, which is a power of $r$.
    \item \emph{(Glauberman.)} Let $H \le X$ with $r \nmid |H|$. Then $H$ fixes a point of $\Omega$, and if $\omega$ is fixed by $H$, then the set of points of $\Omega$ fixed by $H$ is $\omega\,\Cen{\Lambda}{H} = \{\omega\lambda \mid \lambda \in \Cen{\Lambda}{H}\}$.
    \item Let $N \nrm X$ act trivially on $\Lambda$. If $\Lambda$ is irreducible, then $N$ acts either trivially or transitively on $\Omega$. If $N$ is perfect, then $N$ acts trivially on $\Omega$.
\end{enumerate}
\end{lemma}

\begin{proof}
(a) This holds because $\Lambda$ acts regularly on $\Omega$, and $|\Lambda|$ is a power of $r$.

(b) The group $H$ acts on the abelian, hence solvable, group $\Lambda$ by automorphisms, $(|H|,|\Lambda|)=1$, $\Lambda$ acts transitively on $\Omega$, and the compatibility condition of Glauberman's lemma \cite[Lemma~3.24]{is08} is the identity $(\omega\lambda)^h = \omega^h\lambda^h$. Hence, $H$ fixes some $\omega \in \Omega$ by \cite[Lemma~3.24(a)]{is08}. If $\omega$ and $\omega'$ are fixed by $H$, then $\omega' = \omega\mu$ for some $\mu \in \Cen{\Lambda}{H}$ by \cite[Lemma~3.24(b)]{is08}. Conversely, $(\omega\lambda)^h = \omega\lambda^h = \omega\lambda$ for $\lambda \in \Cen{\Lambda}{H}$ and $h \in H$.

(c) Let $n \in N$ and $\omega \in \Omega$. Since $\Lambda$ acts regularly on $\Omega$, there is a unique $\delta \in \Lambda$ with $\omega^n = \omega\,\delta$. For $\lambda \in \Lambda$, we have $(\omega\lambda)^n = \omega^n\lambda^n = (\omega\lambda)\,\delta$, since $N$ acts trivially on $\Lambda$. As $\Omega = \omega\Lambda$, it follows that $\delta$ depends only on $n$, and we write $\delta(n)$. Thus, $\omega^n = \omega\,\delta(n)$ for all $\omega \in \Omega$ and $n \in N$. For $n,m \in N$, we have $\omega\,\delta(nm) = \omega^{nm} = (\omega\,\delta(n))^m = \omega^m\,\delta(n)^m = \omega\,(\delta(n)+\delta(m))$, so $\delta\colon N \to \Lambda$ is a homomorphism. Its kernel is the kernel of the action of $N$ on $\Omega$, and the $N$-orbit of $\omega$ is $\omega\,\delta(N)$. For $x \in X$, we have $\omega^x\,\delta(n^x) = (\omega^x)^{n^x} = (\omega^n)^x = \omega^x\,\delta(n)^x$, so $\delta(n^x) = \delta(n)^x$. Hence, $\delta(N)$ is an $\F_rX$-submodule of $\Lambda$. If $\Lambda$ is irreducible, then $\delta(N)$ is $0$ or $\Lambda$, so $N$ acts trivially or transitively on $\Omega$. If $N$ is perfect, then its abelian quotient $\delta(N) \cong N/\ker\delta$ is trivial, so $N$ acts trivially on $\Omega$.
\end{proof}

In our application, the point stabilizers of $\Omega$ in $X$ satisfy the following conditions.

\begin{definition}\label{d:admissible}
Let $X$ be a finite group. A subgroup $Y \le X$ is \emph{admissible} in $X$ if
\begin{enumerate}[label=(C\arabic*)]
    \item\label{C1} $Y<X$ and $4 \nmid [X:Y]$;
    \item\label{C2} if $[X:Y]$ is even, then $Y$ is solvable and has abelian Sylow $2$-subgroups;
    \item\label{C3} $Y/\mr{Sol}(Y)$ is trivial or isomorphic to $\mr{A}_6$, $\mr{A}_7$ or $\mr{M}_{10}$.
\end{enumerate}
An affine $X$-set is \emph{admissible} if all of its point stabilizers are admissible in $X$.
\end{definition}

For a nonzero integer $n$, we write $v_2(n)$ for the exponent of $2$ in $n$; thus \ref{C1} says that $v_2([X:Y]) \le 1$. In a minimal counterexample to Theorem~\ref{t:main}, conditions \ref{C1} and \ref{C2} follow from Clifford theory and the theorems of Higgs--Moret\'o and Gluck--Wolf, and \ref{C3} follows from the minimality, see \hyperref[step:6]{Step~6} in the proof of Theorem~\ref{t:reduction}.

We record some properties of admissible subgroups and admissible affine sets that we use repeatedly.

\begin{lemma}\label{l:oddindex}
Let $X$ be a finite group whose Sylow $2$-subgroups have derived length at least $3$. Then every admissible subgroup of $X$ has odd index.
\end{lemma}

\begin{proof}
Let $Y$ be admissible in $X$ with $[X:Y]$ even. Then $v_2([X:Y]) = 1$ by \ref{C1}, so a Sylow $2$-subgroup $Q$ of $Y$ has index $2$ in a Sylow $2$-subgroup $P$ of $X$, and $Q$ is abelian by \ref{C2}. Since $Q \nrm P$ and $P/Q$ is abelian, $P' \le Q$, so $P''=1$, contradicting the assumption that $P$ has derived length at least $3$.
\end{proof}

\begin{lemma}\label{l:criteria}
Let $\Omega$ be an admissible affine $X$-set over $\Lambda$.
\begin{enumerate}[label=(\alph*)]
    \item \emph{(Two primes.)} If a prime $s$ divides $[X:X_\omega]$ for every $\omega \in \Omega$, then $s=r$. In particular, no two distinct primes divide the index of every point stabilizer.
    \item \emph{(Coprime fixed points.)} Every $r'$-subgroup $T$ of $X$ fixes a point of $\Omega$, so it is contained in a point stabilizer, which is an admissible subgroup of $X$. In particular, every maximal subgroup of $X$ of order coprime to $r$ is admissible.
\end{enumerate}
\end{lemma}

\begin{proof}
(a) By Lemma~\ref{l:affine}(a), the orbit sizes $[X:X_\omega]$ sum to $|\Lambda|$, a power of $r$. If $s$ divides all of them, then $s$ divides $|\Lambda|$, so $s=r$.

(b) The first statement is Lemma~\ref{l:affine}(b), and point stabilizers are admissible since $\Omega$ is. A maximal subgroup $M$ of $X$ of order coprime to $r$ fixes a point $\omega$, so $M \le X_\omega < X$ by \ref{C1}. Hence $M = X_\omega$ is admissible.
\end{proof}

The next lemma bounds $|\Lambda|$ by counting fixed points. Part (b) is generalized from \cite[Lemma~6.8]{na13}.

\begin{lemma}\label{l:counting}
Let $\Omega$ be an affine $X$-set over $\Lambda$.
\begin{enumerate}[label=(\alph*)]
    \item Let $\mc{Q}$ be a set of subgroups of $X$ such that every point of $\Omega$ is fixed by some member of $\mc{Q}$. Then $|\Lambda| \le \sum_{Q \in \mc{Q}} |\Cen{\Lambda}{Q}|$.
    \item Suppose that $4 \nmid [X:X_\omega]$ for all $\omega \in \Omega$, and let $Y \nrm X$ have even order. Then
    \begin{align*}
        |\Lambda| \le \sum_{\substack{Q \le P \in \mr{Syl}_2(Y) \\ [P:Q]=2}} |\Cen{\Lambda}{Q}|,
    \end{align*}
    where the sum runs over the distinct subgroups $Q$ of $Y$ that have index~$2$ in some Sylow $2$-subgroup of~$Y$. If $r$ is odd and $\varphi$ is the Brauer character of the $\F_rY$-module $\Lambda$, then $|\Cen{\Lambda}{Q}| = r^{[\varphi|_{Q},1_{Q}]}$.
    \item Suppose that every point stabilizer is admissible in $X$ and that $4$ divides $|X|$. Then $|\Lambda| \le \sum_{t} |\Cen{\Lambda}{t}|$, where $t$ runs over the involutions of $X$.
\end{enumerate}
\end{lemma}

\begin{proof}
(a) If $Q \le X$ fixes $\eta \in \Omega$, then $(\eta\lambda)^x = \eta\lambda^x$ for $x \in Q$ and $\lambda \in \Lambda$, so by the regularity of $\Lambda$, the set of points fixed by $Q$ is $\eta\,\Cen{\Lambda}{Q}$. Hence, each $Q \in \mc{Q}$ fixes at most $|\Cen{\Lambda}{Q}|$ points, and the claim follows since $\Omega$ is the union of these sets of fixed points and $|\Omega|=|\Lambda|$.

(b) Let $\omega \in \Omega$. Since $Y \nrm X$, the index $[Y:Y \cap X_\omega] = [YX_\omega:X_\omega]$ divides $[X:X_\omega]$, which is not divisible by $4$. Hence, a Sylow $2$-subgroup of $Y\cap X_\omega$ has index at most $2$ in some $P \in \mr{Syl}_2(Y)$. As $P \neq 1$, it follows that $\omega$ is fixed by some $Q \le P$ with $[P:Q]=2$, and (a) applies. If $r$ is odd, then $\dim_{\F_r} \Cen{\Lambda}{Q} = [\varphi|_Q,1_Q]$, since $|Q|$ is coprime to $r$.

(c) Let $\omega \in \Omega$. Since $4 \nmid [X:X_\omega]$ by \ref{C1}, we have $v_2(|X_\omega|) \ge v_2(|X|) - 1 \ge 1$, so $X_\omega$ contains an involution, and (a) applies.
\end{proof}

For a finite group $H$ and $x \in H$, let $\alpha(x)$ denote the minimal number of conjugates of $x$ that generate the normal closure of $x$ in $H$. If $H$ is simple and $x \neq 1$, then $\alpha(x)$ conjugates of $x$ generate $H$.

\begin{lemma}\label{l:dimbound}
Let $X$ be a nonabelian simple group, let $\Lambda$ be a faithful irreducible $\F_rX$-module, and let $\Omega$ be an admissible affine $X$-set over $\Lambda$. Let $N$ be the number of subgroups of $X$ that have index $2$ in some Sylow $2$-subgroup of $X$, and let $\alpha_2(X)$ be the maximum of $\alpha(t)$ over all involutions $t \in X$. Then
\begin{align*}
    \dim_{\F_r} \Lambda \le \alpha_2(X) \log_r N < \alpha_2(X) \log_r |X|.
\end{align*}
\end{lemma}

\begin{proof}
Since $\Lambda$ is faithful and irreducible, $\Cen{\Lambda}{X}=0$. Since $\Omega$ is admissible, $4 \nmid [X:X_\omega]$ for all $\omega \in \Omega$ by \ref{C1}. By Burnside's transfer theorem, the Sylow $2$-subgroups of $X$ are not cyclic, so they have order at least~$4$. Among the $N$ subgroups in the statement, choose $Q_0$ with $|\Cen{\Lambda}{Q_0}|$ maximal. By Lemma~\ref{l:counting}(b) with $Y=X$, we have $|\Lambda| \le N\,|\Cen{\Lambda}{Q_0}|$. Since $|Q_0| \ge 2$, $Q_0$ contains an involution $t$. Then $\Cen{\Lambda}{Q_0} \le \Cen{\Lambda}{t}$, so that \mbox{$[\Lambda:\Cen{\Lambda}{t}] \le N$}. Let \mbox{$k=\alpha(t)$}, and choose $g_1,\dots,g_k \in X$ such that $X = \langle t^{g_1},\dots,t^{g_k}\rangle$. Since \mbox{$\Cen{\Lambda}{t^{g_i}} = \Cen{\Lambda}{t}^{g_i}$}, we obtain
\begin{align*}
    |\Lambda| = [\Lambda:\Cen{\Lambda}{X}] = \Big[\Lambda:\bigcap_{i=1}^k \Cen{\Lambda}{t^{g_i}}\Big] \le \prod_{i=1}^k [\Lambda:\Cen{\Lambda}{t^{g_i}}] \le N^k.
\end{align*}
This proves the first inequality, since $k \le \alpha_2(X)$. For the second, each subgroup counted by $N$ is one of the $2^{c}-1$ maximal subgroups of some Sylow $2$-subgroup of~$X$, where $2^c = |P/\Phi(P)|$. Hence, $N \le [X:\Norm{X}{P}]\,(2^c-1) < [X:P] \cdot |P| = |X|$.
\end{proof}

\begin{remark}\label{r:cohomology}
Fixing $\eta \in \Omega$ and writing $\eta^x = \eta\, c(x)$ defines a $1$-cocycle $c\colon X \to \Lambda$, that is, $c(xy) = c(x)^y + c(y)$ for all $x,y \in X$, and $\eta\lambda \mapsto \lambda$ identifies $\Omega$ with $\Lambda$, on which $X$ acts by $\lambda \mapsto \lambda^x + c(x)$. In this way, the isomorphism classes of affine $X$-sets over $\Lambda$ correspond to the elements of $H^1(X,\Lambda)$, and $X$ fixes a point of $\Omega$ if and only if the class is trivial. If $\Omega$ is admissible, then every point stabilizer is a proper subgroup of $X$ by~\ref{C1}, so $X$ fixes no point of $\Omega$, and the admissible affine sets correspond to nonzero classes. Hence, for an individual group $X$ and module $\Lambda$, one can test the conclusion of Theorem~\ref{t:affine} by computing $H^1(X,\Lambda)$ and, when it is nonzero, the point stabilizers of the corresponding actions. This could replace the counting tests that we apply to individual groups in Appendix~\ref{a:A3} and \ref{a:A4}. We prefer the counting tests, since they need only Brauer character values and apply uniformly to all modules, whereas the descent in \ref{a:A3} and the general arguments of Section~\ref{s:topquotient} do not need the modules at all.
\end{remark}

\section{The reduction theorem}\label{s:reduction}

In this section, we prove the reduction theorem for Theorem~\ref{t:main}, Theorem~\ref{t:reduction}. We begin by collecting some results that we will need. The first is a lemma on character triples whose relative degrees are odd or not divisible by $4$, which we use repeatedly.

\begin{lemma}\label{l:two}
Let $(G,Z,\theta)$ be a character triple.
\begin{enumerate}[label=(\alph*)]
\item\label{l:odd} If $\chi(1)/\theta(1)$ is odd for all $\chi \in \Irr{G|\theta}$, then $G/Z$ is solvable with abelian Sylow $2$-subgroups.
\end{enumerate}
Suppose now that $4 \nmid \chi(1)/\theta(1)$ for all $\chi \in \Irr{G|\theta}$.
\begin{enumerate}[label=(\alph*),resume]
\item\label{l:even} Let $Z \le M \nrm G$, and suppose that some $\psi \in \Irr{M|\theta}$ has even relative degree $\psi(1)/\theta(1)$. Let $I=I_G(\psi)$. Then $[G:I]$ is odd, $I/M$ is solvable with abelian Sylow $2$-subgroups, and the Sylow $2$-subgroups of $G/M$ are abelian.
\item\label{l:dl3} Let $S/Z=\mr{Sol}(G/Z)$. If $G/S$ is trivial or isomorphic to $\mr{A}_6$, $\mr{A}_7$ or $\mr{M}_{10}$, then the Sylow $2$-subgroups of $G/Z$ have derived length at most $3$.
\end{enumerate}
\end{lemma}

\begin{proof}
\ref{l:odd} Solvability is the theorem of Higgs and Moret\'o \cite{hi98,mo06}. Since $G/Z$ is solvable, the theorem of Gluck and Wolf \cite[Theorem~C]{gw84} applies; it bounds the derived length of the Sylow $p$-subgroups of $G/Z$ by $2e+1$ if $p^{e+1}$ does not divide the relative degrees, and the case $p=2$, $e=0$ gives that the Sylow $2$-subgroups are abelian.

\ref{l:even} Let $\phi \in \Irr{I|\psi}$. By the Clifford correspondence, $\phi^G \in \Irr{G|\psi} \subseteq \Irr{G|\theta}$, so
\begin{align*}
    4 \nmid \frac{\phi^G(1)}{\theta(1)} = [G:I] \cdot \frac{\phi(1)}{\psi(1)} \cdot \frac{\psi(1)}{\theta(1)}.
\end{align*}
Since $\psi(1)/\theta(1)$ is even, both $[G:I]$ and $\phi(1)/\psi(1)$ are odd. Thus, $(I,M,\psi)$ is a character triple whose relative degrees are all odd, so $I/M$ is solvable with abelian Sylow $2$-subgroups by part~\ref{l:odd}. Since $[G:I]$ is odd, a Sylow $2$-subgroup of $I/M$ is a Sylow $2$-subgroup of $G/M$.

\ref{l:dl3} If $G=S$, then $G/Z$ is solvable, and the claim is the case $p=2$, $e=1$ of the theorem of Gluck and Wolf \cite[Theorem~C]{gw84}. Otherwise, the Sylow $2$-subgroups of $G/S$ are nonabelian of derived length $2$; they are dihedral of order $8$ for $\mr{A}_6$ and~$\mr{A}_7$, and semidihedral of order $16$ for $\mr{M}_{10}$. If some $\psi \in \Irr{S|\theta}$ had even relative degree over~$\theta$, then part~\ref{l:even} (with $M=S$) would imply that $G/S$ has abelian Sylow $2$-subgroups, which is false. Therefore, $\psi(1)/\theta(1)$ is odd for all $\psi \in \Irr{S|\theta}$, and the Sylow $2$-subgroups of $S/Z$ are abelian by part~\ref{l:odd}, applied to the character triple~$(S,Z,\theta)$. If $P/Z \in \mr{Syl}_2(G/Z)$, then $(P \cap S)/Z$ is an abelian normal subgroup of $P/Z$, and the quotient $P/(P\cap S) \cong PS/S$ is a Sylow $2$-subgroup of $G/S$, of derived length~$2$. Hence, $P/Z$ has derived length at most $3$.
\end{proof}

The key tools for the reduction are the Glauberman correspondence and the Dade correspondence. We state the form we need, which includes a strengthening of the Dade correspondence that was also used in \cite[Theorem~4.1(b)]{na17}.

\begin{theorem}[Glauberman, Dade]\label{glaubdade}
Let $G$ be a finite group with normal subgroups $L$ and $LQ$, where $Q$ is a $q$-group for some prime $q$ and $q \nmid |L|$. Let $N=\Norm{G}{Q}$ and $C=\Cen{L}{Q}$, and let $Z_q \le Q \cap \Zen{G}$ and $\theta_q \in \Irr{Z_q}$. Then there is a bijection ${}^*:\mathrm{Irr}_Q(L) \rightarrow \Irr{C}$ such that for every $\tau \in \mathrm{Irr}_Q(L)$:
\begin{enumerate}[label=(\roman*)]
\item\label{gd:g} $\tau^*$ is the unique irreducible constituent of $\tau_C$ whose multiplicity is not divisible by $q$;
\item\label{gd:iso} $(I_G(\tau),L,\tau)$ and $(I_N(\tau^*),C,\tau^*)$ are isomorphic character triples;
\item\label{gd:d} the isomorphism in~\ref{gd:iso} can be chosen so that if $\Psi \in \Irr{I_G(\tau) | \tau}$ and $\psi \in \Irr{I_N(\tau^*) | \tau^*}$ correspond, then $\Psi$ lies over $\theta_q$ if and only if $\psi$ lies over $\theta_q$.
\end{enumerate}
\end{theorem}

\begin{proof}
Part~\ref{gd:g} is the Glauberman correspondence \cite[Theorem~2.9]{Na18}. For parts~\ref{gd:iso} and~\ref{gd:d}, let $I=I_G(\tau)$. Then $LQ \le I$, $I = L\,\Norm{I}{Q}$ by the Frattini argument, and $\Norm{I}{Q}=I_N(\tau^*)$, since the Glauberman correspondence commutes with the action of $N$. By \cite[Theorem~3.1]{tu13}, applied with $G,N,U,\theta$ there equal to $I,L,Z_q,\tau$, and \cite[Theorem~7.2]{tu17}, there is a character triple isomorphism $\sigma$ in the sense of \cite[Definition~4.3]{tu17} that commutes with restriction and satisfies $\sigma(\lambda \times \tau) = \lambda \times \tau^*$ for all $\lambda \in \Irr{Z_q}$. In particular, $\sigma(\tau)=\tau^*$, so by \cite[Definition~4.3(1), (2), (9)]{tu17}, $\sigma$ restricts to an isomorphism of character triples from $(I,L,\tau)$ to $(I_N(\tau^*),C,\tau^*)$, which proves~\ref{gd:iso}. If $\Psi \in \Irr{I|\tau}$, then, since $Z_q$ is central, the restriction of $\Psi$ to $Z_q \times L$ is a multiple of $\lambda \times \tau$ for some $\lambda \in \Irr{Z_q}$, so the restriction of $\sigma(\Psi)$ to $Z_q \times C$ is a multiple of $\lambda \times \tau^*$. Hence, $\Psi$ and $\sigma(\Psi)$ lie over the same character of $Z_q$, which proves~\ref{gd:d}.
\end{proof}

The following situation arises from a minimal counterexample to Theorem~\ref{t:main}, and we also use it in Sections~\ref{s:topquotient} and~\ref{s:proofA}. Affine sets and admissible subgroups are defined in Definitions~\ref{d:affine} and~\ref{d:admissible}.

\begin{definition}\label{d:minconf}
A \emph{minimal configuration} is a quadruple $(G,Z,\theta,K)$, where $(G,Z,\theta)$ is a counterexample to Theorem~\ref{t:main} with $|G/Z|$ minimal such that $Z \le \Zen{G}$ is cyclic and $\theta$ is faithful, and $K \nrm G$ is such that $K/Z$ is a minimal normal subgroup of $G/Z$ contained in $S/Z = \mr{Sol}(G/Z)$. For a minimal configuration, we write $\Omega = \Irr{K|\theta}$, $\Lambda = \Irr{K/Z}$ and $\q{G}=G/S$, and $\q{X}=X/S$ for $S \le X \le G$. By \hyperref[step:5]{Step~5} in the proof of Theorem~\ref{t:reduction}, $S$ fixes every $\omega \in \Omega$, and we write $I_{\q{G}}(\omega) = I_G(\omega)/S$.
\end{definition}

\begin{theorem}[Reduction theorem]\label{t:reduction}
Suppose that Theorem~\ref{t:main} is false. Then a minimal configuration exists, and every minimal configuration $(G,Z,\theta,K)$ has the following properties: $S/Z=\mbf{F}(G/Z)$, the group $\q{G}=G/S$ is a nonabelian simple group whose Sylow $2$-subgroups have derived length at most $3$, $K/Z$ is an elementary abelian $r$-group for some prime $r$, $\Lambda=\Irr{K/Z}$ is a faithful irreducible $\F_r\q{G}$-module, and $\Omega=\Irr{K|\theta}$, with $\q{G}$ acting by conjugation and $\Lambda$ acting by multiplication of characters, is an admissible affine $\q{G}$-set over $\Lambda$.
\end{theorem}

\begin{proof}
Suppose that Theorem~\ref{t:main} is false, and let $(G,Z,\theta)$ be a counterexample with $|G/Z|$ minimal. We proceed in a series of steps. Steps~\hyperref[step:1]{1} and~\hyperref[step:2]{2} show that we may assume that $Z \le \Zen{G}$ is cyclic, that $\theta$ is faithful and that $S/Z$ is nontrivial, so that a minimal configuration exists. Steps~\hyperref[step:3]{3}--\hyperref[step:8]{8} apply to every minimal configuration. 

\phantomsection\label{step:1}\emph{Step 1.} \emph{We may assume that $Z$ is a cyclic central subgroup of $G$ and $\theta$ is faithful.} 

By Lemma~\ref{p:simple-reduce}, $(G,Z,\theta)$ is isomorphic to a triple in which $Z$ is cyclic and central and $\theta$ is faithful. This triple has the same quotient $G/Z$ and the same relative degrees, so it is again a counterexample with $|G/Z|$ minimal. In particular, $\theta(1)=1$ and $Z \le \mr{Sol}(G)$, so $S = \mr{Sol}(G)$.

\phantomsection\label{step:2}\emph{Step 2.} \emph{The quotient $S/Z=\mr{Sol}(G/Z)$ is a nontrivial proper subgroup of $G/Z$.}

If $S=G$, then $G/S$ is trivial, so $(G,Z,\theta)$ is not a counterexample to Theorem~\ref{t:main}. 

If $S=Z$, then a minimal normal subgroup $K/Z \nrm G/Z$ is a direct product of isomorphic nonabelian simple groups, $K_1/Z \times \dots \times K_t/Z$. We claim that $K=K_1 K_2 \dots K_t$ is a central product, i.e. $[K_i,K_j]=1$ for $i \neq j$. Since $K_i/Z$ is perfect, we must have $K_i = K_i' Z$. Taking commutators of both sides and using that $Z$ is central, we have $K_i' = K_i''$ so $K_i'$ is perfect. Now, $K_i$ and $K_j$ commute modulo $Z$ for $i \neq j$, so $[K_i,K_j] = [K_i'Z,K_j'Z]=[K_i',K_j']\le Z$. Hence, we have $[K_i',K_j',K_i'] = 1 = [K_j',K_i',K_i']$. By the three subgroups lemma \cite[Lemma 4.9]{is08}, $1 = [K_i',K_i',K_j'] = [K_i'',K_j'] = [K_i',K_j']=[K_i,K_j]$, as claimed.

Now, for each $i$, there exists some element of $\Irr{K_i|\theta}$ with even relative degree over $\theta$ by Lemma~\ref{l:two}\ref{l:odd} since $K_i$ is nonsolvable. Since $K$ is a central product, \cite[Theorem 10.7]{Na18} says that each $\rho \in \Irr{K|\theta}$ can be written as a product $\rho = \rho_1 \cdots \rho_t$ for $\rho_i \in \Irr{K_i|\theta}$, where we write $k=k_1 \dots k_t \in K$ for some $k_i \in K_i$ and evaluate the product by $\rho(k) = \rho_1(k_1) \cdots \rho_t(k_t)$. Since $K/Z \nrm G/Z$, we have $4 \nmid (\rho(1)/\theta(1))$ for all $\rho \in \Irr{K|\theta}$ by Clifford's Theorem. Hence, we must have $t=1$ and so $K/Z$ is a nonabelian finite simple group.

Now let $C/Z = \Cen{G/Z}{K/Z} \nrm G/Z$. Then $[K,C] \le Z$, and we show that in fact $[K,C]=1$. Recall from above that $K=K'Z$, where $K'$ is perfect. We have $[K,C,K]=1=[C,K,K]$, which implies $1=[K,K,C]=[K',C]$ by the three-subgroups lemma. Therefore, $1=[K',C] = [K'Z,C]=[K,C]$, as claimed. Hence, $CK \nrm G$ is a central product. Again, since each $\rho \in \Irr{CK|\theta}$ is a central product of $\rho_1 \in \Irr{K|\theta}$ and $\rho_2 \in \Irr{C|\theta}$ and $(CK,Z,\theta)$ satisfies our hypothesis by Clifford's theorem, the characters in $\Irr{C|\theta}$ must have odd relative degree over $\theta$. So $C/Z$ is solvable by Lemma~\ref{l:two}\ref{l:odd}. That is, $C \le S = Z$ and so $G/Z$ is almost simple. But then $G/Z=G/S$ is isomorphic to $\mr{A}_6$, $\mr{A}_7$ or $\mr{M}_{10}$ by Theorem~\ref{t:simple}, contradicting our choice of $(G,Z,\theta)$ as a counterexample. Thus, $Z < S < G$.

\phantomsection\label{step:3}\emph{Step 3.} \emph{We have $S=\mbf{F}(G)$, the Fitting subgroup of $G$.}

Let $F=\mbf{F}(G)$. Note that $Z \le F$ since $Z$ is a central subgroup of $G$ by Step 1. Suppose for contradiction that $F<S$, so that $R/F=\mbf{O}_q(S/F)$ is nontrivial for some prime $q$. Let $L=\mbf{O}_{q'}(F)$ be the normal $q$-complement in $F$ and let $Q \in \mr{Syl}_q(R)$. Then $Q \not\le F$ and $R = L Q \nrm G$. Note that $Q$ acts coprimely on $L$. Let $N = \Norm{G}{Q}$. Note that $N<G$, since otherwise $Q \nrm G$, so $Q \le F$. We have $G=RN=LN$ by the Frattini argument. Let $C=\Cen{L}{Q} \nrm N$. Define $Z_{q'} = \mbf{O}_{q'}(Z) =  L \cap Z$ and $Z_q = \mbf{O}_q(Z)$, so that $Z=Z_{q'} \times Z_q$. We may then write $\theta = \theta_{q'} \times \theta_q$ for some $\theta_{q'} \in \Irr{Z_{q'}}$ and $\theta_q \in \Irr{Z_q}$. The reader may refer to the subgroup lattice in Figure~\ref{fig:step3} during the following argument.

\begin{figure}[b]
\centering
\captionindent=0pt
\resizebox{0.96\textwidth}{!}{%
\begin{tikzpicture}[x=1cm,y=1cm,
  every node/.style={inner sep=2.5pt},
  corr/.style={<->,>=Stealth,dashed,blue!55!black,thin},
  note/.style={gray!70!black,font=\scriptsize},
  cnote/.style={blue!55!black,font=\scriptsize}]
\node (G)  at (0,5.6) {$G,\ {\color{blue!55!black}\mathrm{X}}$};
\node (IG) at (0,3.6) {$I_G,\ {\color{blue!55!black}\Psi}$};
\node (R)  at (0,2.1) {$R=LQ$};
\node (L)  at (0,0.6) {$L,\ {\color{blue!55!black}\Xi}$};
\node (Q)  at (-2.6,0.6) {$Q\in\mathrm{Syl}_q(R)$};
\node (N)  at (5.6,5.6) {${\color{blue!55!black}\chi},\ N$};
\node (IN) at (5.6,3.6) {${\color{blue!55!black}\psi},\ I_N$};
\node (CZ) at (5.6,2.1) {${\color{blue!55!black}\widetilde{\xi}},\ CZ$};
\node (C)  at (5.6,0.6) {${\color{blue!55!black}\xi},\ C$};
\node (Z)  at (8.0,0.6) {${\color{blue!55!black}\theta},\ Z$};
\node (Zq) at (2.8,-1.0) {$Z_{q'},\ {\color{blue!55!black}\theta_{q'}}$};
\draw (G) -- (IG) -- (R) -- (L);
\draw (R) -- (Q);
\draw (N) -- (IN) -- (CZ) -- (C);
\draw (CZ) -- (Z);
\draw (L) -- (Zq); \draw (C) -- (Zq); \draw (Z) -- (Zq);
\node[cnote,anchor=east] at (-0.1,4.6) {$\Psi^G=\mathrm{X}$};
\node[cnote,anchor=west] at (5.7,4.6) {$\psi^N=\chi$};
\draw[corr] (IG.east) -- node[above,font=\scriptsize,align=center] {Dade\\ correspondence} (IN.west);
\draw[corr] (L.east) -- node[above,font=\scriptsize,align=center] {Glauberman\\ correspondence} (C.west);
\node[note] at (2.8,5.6) {$G=LN,\ L\cap N=C$};
\node[note] at (2.8,4.75) {$[G:I_G]=[N:I_N]$};
\node[note] at (2.8,2.1) {$I_G/L\cong I_N/C$};
\end{tikzpicture}
}
\caption{Subgroup lattice for Step 3: $R=LQ \nrm G$, \mbox{$N=\Norm{G}{Q}$}, $C=\Cen{L}{Q}$.}\label{fig:step3}
\end{figure}

We show that $(N,Z,\theta)$ satisfies the hypothesis of Theorem~\ref{t:main}. Let $\chi \in \Irr{N|\theta}$. By \cite[Lemma~6.8(d)]{Na18}, restriction defines a bijection \mbox{$\Irr{CZ|\theta} \rightarrow \Irr{C|\theta_{q'}}$}. Then $\chi$ lies over some $\til{\xi} \in \Irr{CZ|\theta}$ which restricts irreducibly to $\xi \in \Irr{C|\theta_{q'}}$ by this bijection.

This bijection commutes with conjugation by elements of $N$, since it is given by restriction and $N$ normalizes $C$ and $CZ$. Hence the stabilizers in $N$ of $\til{\xi}$ and $\xi$ coincide, and we define $I_N := I_N(\xi) = I_N(\til{\xi})$, where $I_N(\xi) = \{x \in N \mid \xi^x=\xi \}$. Now let $\psi \in \Irr{I_N|\tilde{\xi}}$ such that $\psi^N = \chi$. Note that $\psi$ lies over $\theta$ since it lies over $\tilde{\xi}$. 

For all $\tau \in \mathrm{Irr}_Q(L)$, the Glauberman correspondent $\tau^*$ lies under $\tau$ by definition of the correspondence (see Theorem~\ref{glaubdade}\ref{gd:g}), so the Glauberman correspondence $\mathrm{Irr}_Q(L) \rightarrow \Irr{C}$ restricts to a bijection ${}^*: \mathrm{Irr}_Q(L|\theta_{q'}) \rightarrow \Irr{C|\theta_{q'}}$. By the bijectivity of ${}^*$, $\mathrm{Irr}_Q(L|\theta_{q'})$ is nonempty. Let $\Xi \in \mr{Irr}_Q(L|\theta_{q'})$ be the Glauberman $q$-correspondent of $\xi \in \Irr{C|\theta_{q'}}$ and set $I_G=I_G(\Xi)$. By the Dade correspondence (Theorem~\ref{glaubdade}\ref{gd:iso}), $(I_G,L,\Xi)$ and $(I_N,C,\xi)$ are isomorphic character triples. Let $\Psi \in \Irr{I_G|\Xi}$ be the Dade correspondent of $\psi$. Of course, $\Psi$ lies over $\theta_{q'}$ since it lies over $\Xi$. Furthermore, by the strengthened Dade correspondence, Theorem~\ref{glaubdade}\ref{gd:d}, $\Psi$ lies over $\theta_q$ since $\psi$ lies over $\theta_q$. Hence, $\Psi$ lies over $\theta = \theta_{q'} \times \theta_q$. Then $\mr{X}=\Psi^G \in \Irr{G|\theta}$, and we write
\begin{align*}
    \frac{\mr{X}(1)}{\theta(1)} &= \frac{\Psi^G(1)}{\theta(1)} = [G:I_G] \cdot \frac{\Psi(1)}{\Xi(1)} \cdot \frac{\Xi(1)}{\theta(1)}, \\
    \frac{\chi(1)}{\theta(1)} &= \frac{\psi^N(1)}{\theta(1)} = [N:I_N] \cdot \frac{\psi(1)}{\xi(1)} \cdot \frac{\xi(1)}{\theta(1)}.
\end{align*}
By hypothesis, $4 \nmid \mr{X}(1)/\theta(1)$. Since $G=LN$, we have $G/L \cong N/N\cap L = N/C$, and $I_G/L \cong I_N/C$ by Dade's isomorphism, so $[G:I_G] = |G/L|/|I_G/L| = |N/C|/|I_N/C| = [N:I_N]$. Next, by the character triple isomorphism of Dade, we have $\Psi(1)/\Xi(1) = \psi(1)/\xi(1)$. Finally, $L$ is nilpotent, so $C \lhd \lhd L$; since $\xi$ lies under $\Xi$ in the Glauberman correspondence, we have $\xi(1) \mid \Xi(1)$ by a repeated application of Clifford's theorem, so $\xi(1)/\theta(1)$ divides $\Xi(1)/\theta(1)$. Hence $\chi(1)/\theta(1)$ divides $\mr{X}(1)/\theta(1)$, and so $\chi(1)/\theta(1)$ is not divisible by $4$ for every $\chi \in \Irr{N|\theta}$. That is, $(N,Z,\theta)$ satisfies the hypothesis of Theorem~\ref{t:main} and $|N/Z| < |G/Z|$. By the minimality of $|G/Z|$, the character triple $(N,Z,\theta)$ satisfies the conclusion of Theorem~\ref{t:main}, which is a statement about the structure of $N/\mr{Sol}(N)$.

Finally, recall that $G=LN$ and $L \le S$, so $G=SN$ and then $G/S \cong N/N\cap S$. This means $\mr{Sol}(N) = N \cap S$. Hence, $G/\mr{Sol}(G) \cong N/\mr{Sol}(N)$, which means $(G,Z,\theta)$ satisfies the conclusion of Theorem~\ref{t:main}, contradicting that it is a counterexample. Therefore, $F=S$.

\phantomsection\label{step:4}\emph{Step 4.} \emph{If $K/Z$ is a minimal normal subgroup of $G/Z$ contained in $S/Z$, then $K/Z$ is central in $S/Z$, so $S$ fixes $\Irr{K/Z}$ pointwise, and $\Irr{K|\theta}$ is an affine $G$-set over the irreducible $\F_rG$-module $\Irr{K/Z}$.}

Let $K/Z$ be a minimal normal subgroup of $G/Z$ contained in $S/Z$. Since $S/Z$ is nilpotent by \hyperref[step:3]{Step~3}, $K/Z$ is an elementary abelian $r$-group for some prime $r$. Since $K/Z$ is abelian and $\theta$ is $K$-invariant, the group $\Lambda := \Irr{K/Z}$ of linear characters acts on $\Irr{K|\theta}$ by multiplication, and this action is transitive: if $\mu,\mu' \in \Irr{K|\theta}$, then by Frobenius reciprocity, $\mu'$ is a constituent of $(\mu_Z)^K = \mu \cdot (1_Z)^K = \sum_{\lambda \in \Lambda} \mu\lambda$, where the first equality follows directly from the definition of induced class functions, and each $\mu\lambda$ is irreducible. As $\Lambda$ is abelian, all elements of $\Irr{K|\theta}$ have the same stabilizer $\Lambda_0 \le \Lambda$ under this action, and $\Lambda_0$ is $G$-invariant since $(\mu\lambda)^g = \mu^g \lambda^g$ for $g \in G$. Let $U/Z = \bigcap_{\lambda \in \Lambda_0} \ker \lambda$. By the duality between subgroups of $K/Z$ and subgroups of $\Lambda$ \cite[Problem 2.7]{is76}, $U/Z$ is a $G$-invariant subgroup of $K/Z$ with $(U/Z)^\perp = \Lambda_0$, where $(U/Z)^\perp$ denotes the set of $\lambda \in \Lambda$ with $U/Z \le \ker\lambda$. So $U=Z$ or $U=K$, since $K/Z$ is minimal normal in $G/Z$. Furthermore, all elements of $\Irr{K|\theta}$ have the same degree, and $[\theta^K,\mu] = [\theta,\mu_Z] = \mu(1)$ for $\mu \in \Irr{K|\theta}$ since $\theta$ is linear. Hence, $|K/Z| = \theta^K(1) = [\Lambda:\Lambda_0]\,\mu(1)^2$. 

If $U=Z$, then $\Lambda_0=\Lambda$, so $\Irr{K|\theta}=\{\mu\}$ for a single $G$-invariant character $\mu$ with $\mu(1)^2 = |K/Z|$. Then $(G,K,\mu)$ is a character triple satisfying the hypothesis of Theorem~\ref{t:main} since $\Irr{G|\mu}=\Irr{G|\theta}$, and we are done since $|G/K|<|G/Z|$. So $U=K$ and $\Lambda_0$ is trivial, which means that $|\Irr{K|\theta}|=[\Lambda:\Lambda_0]=|\Lambda|=|K/Z|$, so every $\mu \in \Irr{K|\theta}$ is linear by the equation $|K/Z| = [\Lambda:\Lambda_0]\,\mu(1)^2$, and $\Lambda$ acts regularly on $\Irr{K|\theta}$. Fix $\tau \in \Irr{K|\theta}$ for the rest of this step and \hyperref[step:5]{Step~5}. Since $Z$ is central, $\tau_Z = \tau(1)\,\theta = \theta$, so $\tau$ extends $\theta$, and $\Irr{K|\theta} = \tau\Lambda$. Again we emphasize that $I_G(\tau) < G$; otherwise, we are finished since $(G,K,\tau)$ is a character triple satisfying the hypothesis and $|G/K|<|G/Z|$. Moreover, $K/Z \le \Zen{S/Z}$ since $S/Z$ is nilpotent by \hyperref[step:3]{Step~3} and $K/Z$ is minimal normal. So if we define an action of $S$ on $K/Z$ via the conjugation action of $S/Z$ on $K/Z$, then $S$ fixes $K/Z$ pointwise, and hence $S$ fixes every $\lambda \in \Lambda$.

Finally, write $\Omega=\Irr{K|\theta}$. We regard the elementary abelian $r$-group $\Lambda$ as an $\F_rG$-module, whose addition is the multiplication of characters. Then $\Omega$ is an affine $G$-set over $\Lambda$ in the sense of Definition~\ref{d:affine}, where $G$ acts on both by conjugation and $\Lambda$ acts on $\Omega$ by multiplication: $\Lambda$ acts regularly on $\Omega = \tau\Lambda$ as shown above, and $(\omega\lambda)^g = \omega^g\lambda^g$ for $\omega \in \Omega$, $\lambda \in \Lambda$ and $g \in G$. Moreover, $\Lambda$ is an irreducible $\F_rG$-module, since $\perp$ is a $G$-equivariant bijection between the subgroups of $K/Z$ and those of $\Lambda$ \cite[Problem 2.7]{is76}, and $K/Z$ is a minimal normal subgroup of $G/Z$. 

\phantomsection\label{step:5}\emph{Step 5.}  \emph{$S$ fixes $\Irr{K|\theta}$ pointwise.}

By \hyperref[step:4]{Step~4}, the normal subgroup $S$ of $G$ acts trivially on the irreducible $\F_rG$-module~$\Lambda$, so by Lemma~\ref{l:affine}(c), $S$ acts trivially or transitively on $\Omega$. Suppose that $S$ acts transitively on $\Omega$, and let $I = I_G(\tau)$ with $\tau$ as in Step~4. Then $G = SI$. Indeed, for $g \in G$ we have $\tau^g \in \Omega = \tau^S$, so $\tau^g = \tau^s$ for some $s \in S$; hence $gs^{-1} \in I$ and $g \in IS = SI$. Thus, $I/(I\cap S) \cong G/S$. Since $G/S$ has no nontrivial solvable normal subgroup, $(I\cap S)/K = \mr{Sol}(I/K)$, and $I/K$ is nonsolvable. For $\chi \in \Irr{I|\tau}$, we have $\chi^G \in \Irr{G|\theta}$ by the Clifford correspondence, and $\chi^G(1)/\theta(1) = [G:I]\,\chi(1)/\tau(1)$, so $4 \nmid \chi(1)/\tau(1)$. Thus, $(I,K,\tau)$ satisfies the hypothesis of Theorem~\ref{t:main}, and $|I/K|<|G/Z|$, so $I/(I\cap S) \cong G/S$ is isomorphic to $\mr{A}_6$, $\mr{A}_7$ or $\mr{M}_{10}$ by the minimality of $|G/Z|$. This contradicts that $(G,Z,\theta)$ is a counterexample. Hence, $S$ fixes every element of~$\Omega$. 

\phantomsection\label{step:6}\emph{Step 6.} \emph{The set $\Omega$ is an affine $\q{G}$-set over the irreducible $\F_r\q{G}$-module $\Lambda$, every point stabilizer $I_{\q{G}}(\omega)=I_G(\omega)/S$ is admissible in $\q{G}$, and the Sylow $2$-subgroups of $\q{G}$ have derived length at most $3$.}

By Steps~\hyperref[step:4]{4} and~\hyperref[step:5]{5}, $S$ acts trivially on $\Lambda$ and on $\Omega$, so the actions of $G$ factor through~$\q{G}$, and $\Omega$ is an affine $\q{G}$-set over the irreducible $\F_r\q{G}$-module $\Lambda$ by Step~4. We first show that $I_{\q{G}}(\omega)<\q{G}$ for all $\omega \in \Omega$. Otherwise, $(G,K,\omega)$ is a character triple for some $\omega \in \Omega$ with $\Irr{G|\omega} \subseteq \Irr{G|\theta}$ and $|G/K| < |G/Z|$, so $(G,K,\omega)$ satisfies the conclusion of Theorem~\ref{t:main} by minimality. As $\mr{Sol}(G/K) = S/K$, this means that $(G,Z,\theta)$ satisfies the conclusion of Theorem~\ref{t:main}, a contradiction.

Next, let $\omega \in \Omega$ and $I = I_G(\omega)$, so that $\q{I} = I_{\q{G}}(\omega)<\q{G}$. By the Clifford correspondence, $\chi^G \in \Irr{G|\theta}$ for every $\chi \in \Irr{I|\omega}$. Since $\omega(1)=\theta(1)=1$, we have $4 \nmid \chi^G(1)/\theta(1) = [\q{G}:\q{I}] \cdot \chi(1)/\omega(1)$ for all $\chi \in \Irr{I|\omega}$. In particular, $4 \nmid [\q{G}:\q{I}]$, and the character triple $(I,K,\omega)$ satisfies the hypothesis of Theorem~\ref{t:main}. If $[\q{G}:\q{I}]$ is even, then $\chi(1)/\omega(1)$ is odd for all $\chi \in \Irr{I|\omega}$, so $I/K$ is solvable with abelian Sylow $2$-subgroups by Lemma~\ref{l:two}\ref{l:odd}, and hence so is its quotient $\q{I}$. This proves \ref{C1} and \ref{C2}. For \ref{C3}, note that $S/K$ is a solvable normal subgroup of $I/K$, so $\q{I}/\mr{Sol}(\q{I}) \cong (I/K)/\mr{Sol}(I/K)$. If $I/K$ is solvable, this quotient is trivial. Otherwise, $(I,K,\omega)$ satisfies the conclusion of Theorem~\ref{t:main} by the minimality of $|G/Z|$, since $|I/K|<|G/Z|$, and so $(I/K)/\mr{Sol}(I/K)$ is isomorphic to $\mr{A}_6$, $\mr{A}_7$ or $\mr{M}_{10}$.

Finally, let $\omega \in \Omega$, let $I = I_G(\omega)$ and let $\q{P} \in \mr{Syl}_2(\q{G})$. If $[\q{G}:\q{I}]$ is even, then a Sylow $2$-subgroup of $\q{I}$ is abelian by \ref{C2}, and by \ref{C1} a conjugate of it has index $2$ in $\q{P}$. Hence, $\q{P}$ has an abelian normal subgroup of index $2$, and so $\q{P}$ has derived length at most~$2$. If $[\q{G}:\q{I}]$ is odd, then $\q{I}$ contains a Sylow $2$-subgroup of $\q{G}$. As shown above, $(I,K,\omega)$ satisfies the hypothesis of Theorem~\ref{t:main}, and $(I/K)/\mr{Sol}(I/K)$ is trivial or isomorphic to $\mr{A}_6$, $\mr{A}_7$ or $\mr{M}_{10}$. By Lemma~\ref{l:two}\ref{l:dl3}, the Sylow $2$-subgroups of $I/K$, and hence those of its quotient $\q{I}$, have derived length at most $3$.

\phantomsection\label{step:7}\emph{Step 7.} \emph{The top quotient $\q{G}=G/S$ is a nonabelian finite simple group.}

Suppose for contradiction that $\q{G}$ is not simple. 

(1) \emph{Let $\q{M}$ be a minimal normal subgroup of $\q{G}$. Then $\q{M} \cong \mr{A}_6$ or $\mr{A}_7$.}

Since $\q{G}$ is not simple, $\q{M}<\q{G}$. Note that $\mr{Sol}(M) \, \mr{char} \, M \nrm G$, so $\mr{Sol}(M) \nrm G$ and hence $\mr{Sol}(M) = S$; in particular, $\q{M}$ is nonsolvable. We have that $4 \nmid \chi(1)/\theta(1)$ for all $\chi \in \Irr{M|\theta}$ by Clifford's theorem, so $(M,Z,\theta)$ satisfies the conclusion of Theorem~\ref{t:main} since $|M/Z| < |G/Z|$. Hence, $\q{M} = M/\mr{Sol}(M)$ is isomorphic to $\mr{A}_6$, $\mr{A}_7$ or $\mr{M}_{10}$. As a minimal normal subgroup, $\q{M}$ is characteristically simple, so $\q{M} \cong \mr{A}_6$ or $\mr{A}_7$.

(2) \emph{The group $\q{G}$ is almost simple with socle $\q{M}$. Hence, $\q{G}$ is isomorphic to $\mr{S}_6$, $\mr{PGL}_2(9)$ or $\mr{Aut}(\mr{A}_6)$ if $\q{M} \cong \mr{A}_6$, and $\q{G} \cong \mr{S}_7$ if $\q{M} \cong \mr{A}_7$.}

Let $\q{N} = \Cen{\q{G}}{\q{M}} \nrm \q{G}$. Since $\q{M}$ is nonabelian simple, $\q{M} \cap \q{N} = 1$; that is, $M \cap N = S$. Suppose for contradiction that $\q{N} \neq 1$. As in (1), $\q{N}$ is nonsolvable and $(N,Z,\theta)$ satisfies the conclusion of Theorem~\ref{t:main}, so $\q{N} = N/\mr{Sol}(N)$ is isomorphic to $\mr{A}_6$, $\mr{A}_7$ or $\mr{M}_{10}$. In particular, $\q{N}$ has nonabelian Sylow $2$-subgroups. On the other hand, $M/Z$ is nonsolvable, so some $\psi \in \Irr{M|\theta}$ has even relative degree $\psi(1)/\theta(1)$ by Lemma~\ref{l:two}\ref{l:odd}. Since $MN \nrm G$, the triple $(MN,Z,\theta)$ satisfies the hypothesis of Lemma~\ref{l:two}\ref{l:even} by Clifford's theorem. Applying Lemma~\ref{l:two}\ref{l:even} with $MN$ in place of $G$, we find that $MN/M \cong N/(M\cap N) = \q{N}$ has abelian Sylow $2$-subgroups, a contradiction. Thus, $\Cen{\q{G}}{\q{M}}=1$, and $\q{G}$ is almost simple with socle~$\q{M}$. Since $(G,Z,\theta)$ is a counterexample, $\q{G}$ is not isomorphic to $\mr{M}_{10}$, and $\q{G} \neq \q{M}$ since $\q{G}$ is not simple. The claim follows since $\mr{Aut}(\mr{A}_7) \cong \mr{S}_7$ and the groups $\q{G}$ with $\mr{A}_6 < \q{G} \le \mr{Aut}(\mr{A}_6)$ are $\mr{S}_6$, $\mr{PGL}_2(9)$, $\mr{M}_{10}$ and $\mr{Aut}(\mr{A}_6)$.

(3) \emph{The group $\q{M}$ fixes no element of $\Omega$, and $\q{M}$ acts nontrivially on $\Lambda$.}

Suppose that $\q{M}$ fixes $\omega \in \Omega$. Then $\q{M} \le I_{\q{G}}(\omega) < \q{G}$, so $[\q{G}:I_{\q{G}}(\omega)]$ is $2$ or $4$ by~(2). By \hyperref[step:6]{Step~6} and \ref{C1}, $[\q{G}:I_{\q{G}}(\omega)]=2$, and then $I_{\q{G}}(\omega)$ is solvable by \ref{C2}. This is impossible since $I_{\q{G}}(\omega)$ contains $\q{M}$. If $\q{M}$ acted trivially on $\Lambda$, then, since $\q{M}$ is perfect, $\q{M}$ would fix every element of $\Omega$ by Lemma~\ref{l:affine}(c), which we have just shown to be impossible.

(4) \emph{Contradiction.} By (2), $\q{G}$ is isomorphic to $\mr{S}_6$, $\mr{PGL}_2(9)$, $\mr{Aut}(\mr{A}_6)$ or $\mr{S}_7$. By \hyperref[step:6]{Step~6}, $\Omega$ is an admissible affine $\q{G}$-set, so Lemma~\ref{l:criteria} applies to it. By the computation in Appendix~\ref{a:A3}, it excludes every prime $r$, except $r=5$ for $\q{G} \cong \mr{PGL}_2(9)$. In that case, $\Lambda$ is a faithful irreducible $\F_5\q{G}$-module, since by (3) its kernel is a normal subgroup of $\q{G}$ not containing $\q{M}$, and the inequality of Lemma~\ref{l:counting}(b) with $X=Y=\q{G}$ fails for every such module (\ref{a:A3}).

Hence, the assumption that $\q{G}$ is not simple leads to a contradiction. Therefore, $\q{G}$ is simple.

\phantomsection\label{step:8}\emph{Step 8.} \emph{Conclusion.}

By Steps~\hyperref[step:2]{2} and~\hyperref[step:3]{3}, $S/Z = \mbf{F}(G)/Z = \mbf{F}(G/Z)$ is nontrivial, where the second equality holds because $Z$ is central in $G$. By \hyperref[step:7]{Step~7}, $\q{G}$ is a nonabelian simple group, and by \hyperref[step:6]{Step~6}, its Sylow $2$-subgroups have derived length at most $3$, and $\Omega$ is an admissible affine $\q{G}$-set over the irreducible $\F_r\q{G}$-module $\Lambda$. It remains to show that $\Lambda$ is faithful. The kernel of the action of $\q{G}$ on $\Lambda$ is a normal subgroup of the simple group $\q{G}$. If it were $\q{G}$, then $\q{G}$, which is perfect, would fix every element of $\Omega$ by Lemma~\ref{l:affine}(c), contradicting Step~6. Hence, $\Lambda$ is a faithful $\F_r\q{G}$-module. This completes the proof of Theorem~\ref{t:reduction}.
\end{proof}

\section{Simple groups with admissible affine sets}\label{s:topquotient}

In this section, we prove the following theorem on finite simple groups.

\begin{theorem}\label{t:affine}
Let $X$ be a finite nonabelian simple group whose Sylow $2$-subgroups have derived length at most $3$, and let $\Lambda$ be a faithful irreducible $\F_rX$-module for a prime $r$. If there is an admissible affine $X$-set over $\Lambda$ (Definitions~\ref{d:affine} and~\ref{d:admissible}), then $X \cong \psl{2}{q}$, where $q \equiv 5 \; (8)$ is a power of a prime $p \neq r$.
\end{theorem}

The proof of Theorem~\ref{t:affine} uses the classification of finite simple groups for the second time. The key point is Lemma~\ref{l:rankcut}: the hypothesis on the Sylow $2$-subgroups leaves only finitely many alternating and sporadic groups, and finitely many families of groups of Lie type of bounded rank, which makes a case-by-case elimination possible. 

\begin{definition}\label{d:sets}
We use the following sets of isomorphism classes of finite nonabelian simple groups of Lie type; the last three are subsets of $\mathscr{L}$.
\begin{description}[nolistsep,leftmargin=2.5em,labelwidth=2em,font=\normalfont]
\item[$\mathscr{L}$] The simple groups $\psl{n}{q}$ with $2 \le n \le 8$, $\mr{PSU}_n(q)$ with $3 \le n \le 8$, $\mr{PSp}_{2m}(q)$ with $2 \le m \le 4$, $\mr{P\Omega}^\pm_8(q)$, $\mr{P\Omega}^\pm_{10}(q)$, ${}^3D_4(q)$, $G_2(q)$, ${}^2B_2(q)$ with $q=2^{2e+1}$, ${}^2G_2(q)$ with $q=3^{2e+1}$, and $\Omega_7(q)$, $\Omega_9(q)$ with $q$ odd, where $q$ is a prime power. These are the groups of Lie type that remain by Lemma~\ref{l:rankcut}.
\item[$\mathscr{E}_1$] The groups $\psl{3}{3}$, $\psl{3}{4}$, $\mr{PSU}_3(3)$, $\mr{PSU}_3(5)$, $\mr{PSU}_4(3)$, $\mr{PSU}_5(2)$, $\mr{PSp}_4(3)$, $\mr{PSp}_6(2)$, $\mr{PSp}_8(2)$, $\Omega_7(3)$, $\mr{P\Omega}^+_8(3)$, $G_2(3)$, $\mr{A}_6 \cong \psl{2}{9}$ and $\mr{A}_8 \cong \psl{4}{2}$. These small groups are exceptions in several arguments below; we treat them by computer (Proposition~\ref{p:computer}).
\item[$\mathscr{P}$] The groups $\psl{2}{q}$ with $q \equiv 3,5 \; (8)$. These groups are exceptions in several arguments below; we treat them by counting the points fixed by involutions (Proposition~\ref{p:PSL35}).
\item[$\mathscr{E}_2$] The groups $\psl{2}{q}$ with $q \equiv 1 \; (8)$, or $\psl{3}{q}$ or $\mr{PSU}_3(q)$ with $q \equiv 1 \; (4)$. They are the exceptions in the argument with parabolic subgroups (Proposition~\ref{p:oddcross}).
\end{description}
\end{definition}

\begin{lemma}\label{l:rankcut}
Let $X$ be a finite nonabelian simple group whose Sylow $2$-subgroups have derived length at most $3$. Then $X$ is isomorphic to one of the following groups:
\begin{enumerate}[label=(\alph*)]
\item $\mr{A}_n$ with $5 \le n \le 17$;
\item a sporadic simple group or the Tits group ${}^2F_4(2)'$, other than $\mr{Co}_1$, $\mr{Co}_2$, $\mr{Fi}_{22}$, $\mr{Fi}_{23}$, $\mr{Fi}_{24}'$, $\mr{Ru}$, $\mr{B}$ and $\mr{M}$;
\item a group in the set $\mathscr{L}$ of Definition~\ref{d:sets}.
\end{enumerate}
\end{lemma}

\begin{proof}
By the classification of finite simple groups, $X$ is an alternating group, a sporadic group, the Tits group, or a simple group of Lie type. If $X \cong \mr{A}_n$ with $n \ge 18$, then the Sylow $2$-subgroups of $X$ have derived length at least $4$ (Appendix~\ref{a:A1}). The same holds for $\mr{Co}_1$, $\mr{Co}_2$, $\mr{Fi}_{22}$, $\mr{Fi}_{23}$ and $\mr{Ru}$ by \cite[Table~1]{coss25}, and for $\mr{Fi}_{24}'$, $\mr{B}$ and $\mr{M}$, which contain $\mr{Fi}_{23}$ \cite{onlineatlas}. These groups are therefore excluded.

\phantomsection\label{ss:rank}For the groups of Lie type, let $p$ be the characteristic of $X$. Suppose first that $p$ is odd. Then $Q_8 \le \sl{2}{q} \cong \mr{SU}_2(q)$, so $Q_8 \wr \mr{S}_4$ is a subgroup of $\sl{8}{q}$ and of $\mr{SU}_8(q)$ (block diagonal matrices and permutations of the blocks), $(Q_8 \wr \mr{S}_5)/\gen{-1}$ is a subgroup of $\mr{PSp}_{10}(q)$, and the group $2^{10}{:}\mr{A}_{11}$ of even sign changes and even permutations of an orthonormal basis is a subgroup of $\Omega_{11}(q)$, since it is generated by even sign changes and $3$-cycles: an even sign change is a product of an even number of reflections in vectors of norm $1$, so it has determinant $1$ and spinor norm $1$, and a $3$-cycle has odd order, so it lies in $\Omega_{11}(q)$, which has index $2$ in $\mr{SO}_{11}(q)$. These three groups do not depend on $q$, and their Sylow $2$-subgroups have derived length $4$ (Appendix~\ref{a:A1}). Now $\sl{8}{q}$ embeds in $\psl{n}{q}$ for $n \ge 9$, and similarly $\mr{SU}_8(q)$ embeds in $\mr{PSU}_n(q)$, $\mr{Sp}_{10}(q) \ge Q_8 \wr \mr{S}_5$ in $\mr{PSp}_{2m}(q)$ for $m \ge 6$, and $\Omega_{11}(q)$ in $\Omega_{2m+1}(q)$ for $m \ge 5$ and, as the stabilizer of a nonsingular vector, in $\mr{P\Omega}^\pm_{2m}(q)$ for $m \ge 6$. For the exceptional groups, a Sylow $2$-subgroup of $F_4(q)$ has derived length at least $4$ (Appendix~\ref{a:A1}), and $F_4(q)$ is a subgroup of $E_6(q)$, ${}^2E_6(q)$, $E_7(q)$ and $E_8(q)$. This proves the claim for $p$ odd.

Now suppose that $p=2$. The unitriangular group $\mr{UT}_9(2) \le \sl{9}{q}$ has derived length $\lceil \log_2 9\rceil = 4$, and $\mr{Sp}_{10}(2) \le \mr{Sp}_{10}(q)$ and $\mr{SU}_9(2) \le \mr{SU}_9(q)$ have Sylow $2$-subgroups of derived length~$4$ (Appendix~\ref{a:A1}). Since $q$ is even, the center of $\mr{SU}_n(q)$ has odd order, so $\mr{PSU}_n(q)$ has the same Sylow $2$-subgroups as $\mr{SU}_n(q) \ge \mr{SU}_9(q)$ for~$n\ge 9$. Since $\mr{Sp}_{10}(q) \cong \Omega_{11}(q)$ embeds in $\mr{Sp}_{2m}(q)$ for $m \ge 5$ and in $\Omega^\pm_{2m}(q)$ for $m \ge 6$, this leaves the groups in $\mathscr{L}$ and the exceptional groups. The Sylow $2$-subgroups of $F_4(2)$ have derived length~$4$ (Appendix~\ref{a:A1}), and $F_4(2) \le F_4(q)$, which is a subgroup of $E_6(q)$, ${}^2E_6(q)$, $E_7(q)$ and~$E_8(q)$. Finally, the Sylow $2$-subgroups of ${}^2F_4(q)$ with $q \ge 8$ have derived length at least $4$ (Appendix~\ref{a:A1}), and the Tits group ${}^2F_4(2)'$ is in~(b).
\end{proof}

\phantomsection\label{h:affine}Throughout the rest of this section, unless stated otherwise, $X$, $r$ and $\Lambda$ are as in Theorem~\ref{t:affine}, and $\Omega$ is an admissible affine $X$-set over $\Lambda$. We begin with the alternating groups, the sporadic groups, the Tits group and the groups in $\mathscr{E}_1$.

\begin{proposition}\label{p:computer}
The group $X$ is not isomorphic to $\mr{A}_n$ with $n \ge 6$, to a sporadic simple group, to the Tits group ${}^2F_4(2)'$ or to a group in $\mathscr{E}_1$.
\end{proposition}

\begin{proof}
By Lemma~\ref{l:rankcut}, it remains to treat $\mr{A}_n$ with $6 \le n \le 17$, the sporadic groups and the Tits group in Lemma~\ref{l:rankcut}(b), and the groups in $\mathscr{E}_1$. Let $X$ be one of these groups. Let $\delta=0$ if the Sylow $2$-subgroups of $X$ have derived length at least $3$, and $\delta=1$ otherwise, and let $\mathcal{M}$ be the set of maximal subgroups $M$ of $X$ with $v_2([X:M]) \le \delta$.

A point stabilizer $X_\omega$ is admissible, so $v_2([X:X_\omega]) \le \delta$ by~\ref{C1} and Lemma~\ref{l:oddindex}, and $X_\omega$ lies in a maximal subgroup $M$ of $X$. Then $[X:M]$ divides $[X:X_\omega]$, so~$M \in \mathcal{M}$. Hence, if a prime $s$ divides $[X:M]$ for every $M \in \mc{M}$, then $s$ divides $[X:X_\omega]$ for every $\omega$, so $s=r$ by Lemma~\ref{l:criteria}(a), and every maximal subgroup of $X$ of order prime to $s$ is admissible by Lemma~\ref{l:criteria}(b). In particular, at most one prime has this property.

We computed these primes from the orders of the maximal subgroups of $X$ (Appendix~\ref{a:A3}, Table~\ref{tab:computer}). For all groups except those marked $\ddagger$ in the table, two primes occur, or a single prime $s$ occurs and some maximal subgroup of order prime to $s$ is not admissible; this is a contradiction. For the groups marked $\ddagger$, no prime occurs, or a single prime $s$ occurs and every maximal subgroup of order prime to $s$ is admissible. For these, we replace each non-admissible $M \in \mathcal{M}$ by its maximal subgroups $M'$ with $v_2([X:M']) \le \delta$, and repeat this until only admissible subgroups remain. Every point stabilizer lies in one of the admissible subgroups reached, so the argument above applies to them. This excludes every prime $r$ except $r=5$ for $X \cong \mr{A}_6$, in which case the inequality of Lemma~\ref{l:counting}(b) with $Y=X$ fails for every nontrivial irreducible $\F_5\mr{A}_6$-module $\Lambda$.
\end{proof}

For the groups in $\mathscr{P}$, we now show that $\Lambda$ is in cross characteristic and $q \equiv 5 \; (8)$.

\begin{proposition}\label{p:PSL35}
If $X \in \mathscr{P}$, then $r \neq p$ and $q \equiv 5 \; (8)$.
\end{proposition}

\begin{proof}
Let $X=\psl{2}{q}$ with $q=p^f \ge 5$ and $q \equiv 3,5 \; (8)$, where $p$ is prime. Then $p$ is odd, $f$ is odd, and the Sylow $2$-subgroups of $X$ are isomorphic to $C_2 \times C_2$. Write $q \equiv \delta \; (4)$ with $\delta=\pm1$. The involutions of $X$ form a single conjugacy class, and the centralizer of an involution is dihedral of order $q-\delta$ \cite[Chapter~II, \S 8]{hu67}, so there are $q(q+\delta)/2$ involutions. Fix an involution $z \in X$. We first show that $r \neq p$ in (1) using Lemma~\ref{l:counting}(c), and then that $q \not\equiv 3 \; (8)$ in (2).

(1) \emph{The case $r=p$.} Write \mbox{$[\Lambda,z] = \{v^z - v \mid v \in \Lambda \}$}, so that $|\Lambda| = |\Cen{\Lambda}{z}|\,|[\Lambda,z]|$. Since $z$ is an involution and the characteristic is odd, $[\Lambda,z]$ is the $(-1)$-eigenspace of~$z$. As every point stabilizer of $\Omega$ is admissible and all involutions of $X$ are conjugate to $z$, Lemma~\ref{l:counting}(c) gives $|\Lambda| \le \frac{q(q+\delta)}{2}|\Cen{\Lambda}{z}|$, that is, $|[\Lambda,z]| \le q(q+\delta)/2$. We show that $|[\Lambda,z]| > q(q+\delta)/2$, which is a contradiction. Let $\til{\Lambda}$ be an absolutely irreducible constituent of $\Lambda \otimes_{\F_p} \q{\F}_p$, with Brauer character $\varphi$, and let $\F_p(\varphi)=\F_{p^d}$ be the field generated by the reductions modulo $p$ of the values of $\varphi$. Since Schur indices over finite fields are trivial, $\til{\Lambda}$ can be realized over $\F_{p^d}$, and $\Lambda \otimes_{\F_p} \q{\F}_p \cong \bigoplus_{\sigma} \til{\Lambda}^\sigma$, where $\sigma$ runs over $\mr{Gal}(\F_{p^d}/\F_p)$, by \cite[Theorem~9.21, Corollary~9.23]{is76}. For a module $W$ over a field of odd characteristic, let $a(W)$ and $b(W)$ be the dimensions of the $(+1)$- and $(-1)$-eigenspaces of $z$. Galois conjugation fixes the eigenvalues $\pm 1$ of $z$, so
\begin{align*}
    \dim_{\F_p} [\Lambda,z] = d \cdot b(\til{\Lambda}).
\end{align*}
By \cite[Proposition 5.4.6]{kllieb90}, there is an absolutely irreducible $\sl{2}{q}$-module $V$ with
\begin{align*}
    \til{\Lambda} \cong V \otimes V^{(p^d)} \otimes \cdots \otimes V^{(p^{f-d})},
\end{align*}
a tensor product of $k:=f/d$ Frobenius twists of $V$, and $k$ is odd since $f$ is odd. The central element $-I$ acts on $V$ as a scalar $\pm 1$, and hence on $\til{\Lambda}$ as the same scalar raised to the odd power $k$. Since $\til{\Lambda}$ is a $\psl{2}{q}$-module, $-I$ acts trivially on $V$. So~$V$ is an irreducible $\psl{2}{q}$-module, which is nontrivial since $\til{\Lambda}$ is, and hence faithful since $\psl{2}{q}$ is simple. Therefore, $z$ acts nontrivially on $V$, so $b(V) \ge 1$, and $z$ does not act as $-1$, since otherwise $z$ would be central in $\psl{2}{q}$; so $a(V) \ge 1$. Moreover, $\psl{2}{q}$ is perfect, so $z$ acts on $V$ with determinant $(-1)^{b(V)}=1$. Hence $b(V)$ is even, and so $b(V) \ge 2$. A Frobenius twist raises eigenvalues to a power of $p$, which fixes $\pm 1$, so every factor of $\til{\Lambda}$ has the same eigenspace dimensions $a(V)$ and $b(V)$. The $(-1)$-eigenspace of $z$ on $\til{\Lambda}$ contains the tensor products of eigenvectors in which exactly one factor lies in a $(-1)$-eigenspace, so $b(\til{\Lambda}) \ge k \cdot b(V) \cdot a(V)^{k-1} \ge 2k.$ Therefore, $\dim_{\F_p}[\Lambda,z] = d \cdot b(\til{\Lambda}) \ge 2dk = 2f$, and $|[\Lambda,z]| \ge q^2 > q(q+\delta)/2$, a contradiction.

(2) \emph{The case $q \equiv 3 \; (8)$.} Then $q \ge 11$. Let $Y \le X$ have index prime to $p$. Then $Y$ contains a Sylow $p$-subgroup of $X$, and the only maximal subgroups of $X$ of order divisible by $q$ are the Borel subgroups, of index $q+1$ \cite[Tables 8.1, 8.2]{BHRD13}. Hence, $[X:Y]$ is divisible by $q+1 \equiv 4 \; (8)$, and $Y$ is not admissible by \ref{C1}. Thus, $p$ divides the index of every point stabilizer of $\Omega$, so $r=p$ by Lemma~\ref{l:criteria}(a), contradicting~(1).
\end{proof}

\phantomsection\label{ss:tori}For the groups in $\mathscr{L} \setminus (\mathscr{E}_1 \cup \mathscr{P})$, we now show that the module $\Lambda$ would have to be in cross characteristic.

\begin{proposition}\label{p:tori}
If $X \in \mathscr{L} \setminus (\mathscr{E}_1 \cup \mathscr{P})$, then $r \neq p$. Furthermore, $X$ is not isomorphic to $\psl{2}{q}$ with $q$ even or to ${}^2B_2(q)$, and $r$ is odd if $X \in \mathscr{E}_2$.
\end{proposition}

\begin{proof}
For each group $X$, we choose a subgroup $T$ of $X$ of order coprime to $p$ (with one exception noted in Appendix~\ref{a:tori}) and show that no overgroup of $T$ is admissible. In particular, $T$ does not fix a point, which means $r$ divides $|T|$ by Lemma~\ref{l:criteria}(b), and so $r \neq p$. The other statements follow in the same way: for $\psl{2}{q}$ with $q$ even and for ${}^2B_2(q)$, there are two choices of $T$ with coprime orders, which is impossible; and for the groups in $\mathscr{E}_2$, $|T|$ is odd, so $r$ is odd.

The subgroups $T$ and their maximal overgroups $M$ are determined in Appendix~\ref{a:tori} from \cite{be00,BHRD13} and listed in Table~\ref{tab:overgroups}. Every admissible subgroup containing $T$ lies in a maximal overgroup $M$ of $T$, so it suffices to show that no subgroup of $M$ containing~$T$ is admissible. In $37$ of the $43$ cases listed in Table~\ref{tab:overgroups}, \mbox{$v_2([X:M]) \ge 2$}, so $4$ divides the index of every subgroup of~$M$, and no subgroup of $M$ is admissible by~\ref{C1}. In two cases, this holds unless \mbox{$v_2(q-1)=1$}, and then $v_2([X:M])=1$ and $M$ has nonabelian Sylow $2$-subgroups, so no subgroup of $M$ is admissible by~\ref{C2}. In the remaining four cases, $M$ has a normal subgroup $M_0$ of index $2$ containing $T$, and by~\ref{C3}, we reduce to the maximal overgroups of $T$ in $M_0$, whose indices are divisible by $4$. These six cases are treated in Appendix~\ref{a:tori}.
\end{proof}

\phantomsection\label{ss:parabolic}We record a fact about the subgroups of a group of Lie type that contain a Sylow $p$-subgroup.

\begin{lemma}\label{l:parabolic}
Let $X$ be a finite simple group of Lie type over $\F_q$, where $q$ is a power of an odd prime $p$. Let $U\in\mathrm{Syl}_p(X)$, and let $I$ be a proper subgroup of $X$ containing~$U$. Let $P_J=U_JL_J$ be the smallest standard parabolic subgroup of $X$ containing $I$ with respect to the Borel subgroup $B=N_{X}(U)$. Then $P_J\neq X$ and $O^{p'}(L_J) \le I$.
\end{lemma}

\begin{proof}
A parabolic subgroup containing $U$ contains $N_X(U)=B$, so the parabolic subgroups containing $I$ are standard, and they are closed under intersection since $P_K \cap P_{K'}=P_{K \cap K'}$; hence $P_J$ exists. Moreover, $P_J \neq X$, since $I$ is proper and, by a theorem of Tits \cite[1.6]{se73}, every maximal subgroup of $X$ containing $U$ is a maximal parabolic subgroup. Write $I_L=I \cap L_J$, $U_L=U \cap L_J$ and $B_L=B \cap L_J$. Then $U_L$ is a Sylow $p$-subgroup of $L_J$, and $L_J$ has a split BN-pair of characteristic $p$ with Borel subgroup $B_L=N_{L_J}(U_L)$. The subgroups of $L_J$ containing $B_L$ are the groups $P_{J'} \cap L_J$ with $J' \subseteq J$, and $P_{J'}=U_J(P_{J'} \cap L_J)$ \cite[Proposition~2.6.2 and Theorem~2.6.5]{gls3}. Since $U_J \le U \le I$, we have $I=U_JI_L$ and $U_L \le I_L$. By the minimality of $J$, the group $I_L$ lies in no proper parabolic subgroup of $L_J$: such a subgroup contains $U_L$, hence $B_L$, so it has the form $P_{J'} \cap L_J$ with $J' \subsetneq J$, and then $I=U_JI_L \le P_{J'}$. By Tits' lemma \cite[1.6]{se73}, a subgroup that contains a Sylow $p$-subgroup $U$ and lies in no proper parabolic subgroup contains the normal closure of $U$. Its proof uses only the BN-pair structure of the group, namely the Bruhat decomposition and the rank-one subgroups $\langle U_\beta,U_{-\beta}\rangle$ generated by opposite root subgroups, so it applies to $L_J$. Applied to $I_L \le L_J$, it gives $O^{p'}(L_J) \le I_L \le I$.
\end{proof}

\begin{table}[t]
\centering\small\renewcommand{\arraystretch}{1.15}
\captionindent=0pt
\begin{tabular}{l|l|c|c}
$X$ & even factors of $[X:B]$ & $q=3$ & $q=9$ \\ \hline
$\psl{2}{q}$, $\psl{3}{q}$, $\mr{PSU}_3(q)$ & $\Phi_2$ & -- , $0$, -- & --, $0$, -- \\
$\psl{4}{q}$, $\psl{5}{q}$ & $\Phi_2^2\Phi_4$ & $1$ & $2$ \\
$\psl{6}{q}$, $\psl{7}{q}$ & $\Phi_2^3\Phi_4$ & $1$ & $3$ \\
$\psl{8}{q}$ & $\Phi_2^4\Phi_4^2\Phi_8$ & $3$ & $6$ \\
$\mr{PSU}_4(q)$, $\mr{PSU}_5(q)$ & $\Phi_2^2\Phi_4$ & $3$, $4$ & $2$, -- \\
$\mr{PSU}_6(q)$, $\mr{PSU}_7(q)$ & $\Phi_2^3\Phi_4$ & $4$, $6$ & $3$, -- \\
$\mr{PSU}_8(q)$ & $\Phi_2^4\Phi_4^2\Phi_8$ & $8$ & $6$ \\
$\mr{PSp}_4(q)$ & $\Phi_2^2\Phi_4$ & $3$ & $2$ \\
$\mr{PSp}_6(q)$, $\Omega_7(q)$ & $\Phi_2^3\Phi_4$ & $3$ & $3$ \\
$\mr{PSp}_8(q)$, $\Omega_9(q)$ & $\Phi_2^4\Phi_4^2\Phi_8$ & $7$ & $6$ \\
$\mr{P\Omega}^+_8(q)$, $\mr{P\Omega}^-_8(q)$ & $\Phi_2^4\Phi_4^2$, $\Phi_2^2\Phi_4\Phi_8$ & $4$, $3$ & $5$, $3$ \\
$\mr{P\Omega}^\pm_{10}(q)$ & $\Phi_2^4\Phi_4^2\Phi_8$ & $5$, $7$ & $6$, $6$ \\
$G_2(q)$, ${}^3D_4(q)$ & $\Phi_2^2$ & $2$ & $1$ \\
${}^2G_2(q)$ & $\Phi_2$ & -- & -- \\
\end{tabular}
\caption{The even factors of the index $[X:B]$ of a Borel subgroup $B$ of the groups in $\mathscr{L}$ with $p$ odd, where $\Phi_k$ is the $k$-th cyclotomic polynomial evaluated at $q$. Here $[X:B]=|\hat{X}|_{p'}/|\hat{T}|$, where $\hat{X}$ is the simply connected group with $\hat{X}/\Zen{\hat{X}}\cong X$ and $\hat{T}\le\hat{X}$ is a maximally split torus of order $\Phi_1^{n-1}$ for $\psl{n}{q}$; $(\Phi_1\Phi_2)^{(n-1)/2}$ for $\mr{PSU}_n(q)$ with $n$ odd, and $\Phi_1^{n/2}\Phi_2^{n/2-1}$ with $n$ even; $\Phi_1^m$ for $\mr{PSp}_{2m}(q)$, $\Omega_{2m+1}(q)$ and $\mr{P\Omega}^+_{2m}(q)$; $\Phi_1^{m-1}\Phi_2$ for $\mr{P\Omega}^-_{2m}(q)$; $\Phi_1^2$ for $G_2(q)$; $\Phi_1^2\Phi_3$ for ${}^3D_4(q)$; and $\Phi_1$ for ${}^2G_2(q)$. So $[X:B]$ is a product of values $\Phi_k$ with $k \ge 2$. For $q$ odd, $\Phi_k$ is even if and only if $k$ is a power of $2$, so $v_2([X:B])$ is at least the number of factors $\Phi_{2^i}$, counted with multiplicity. The last two columns give, for $q \in \{3,9\}$, the minimum of $v_2([X:P_J])$ over the nonempty sets $J$ allowed in the proof of Proposition~\ref{p:oddcross} (a dash means that there is no such $J$), computed from the orders of the parabolic subgroups.} \label{tab:parabolic}
\end{table}

We now use the point stabilizers that contain a Sylow $p$-subgroup to show that $X \in \mathscr{E}_2$ if $p$ is odd.

\begin{proposition}\label{p:oddcross}
Let $X \in \mathscr{L} \setminus (\mathscr{E}_1 \cup \mathscr{P})$ with $p$ odd. Then $X \in \mathscr{E}_2$.
\end{proposition}

\begin{proof}
Let $U$ be a Sylow $p$-subgroup of $X$. Since $r \neq p$ by Proposition~\ref{p:tori}, $U$ is an $r'$-group, so it fixes a point $\omega \in \Omega$ by Lemma~\ref{l:criteria}(b), and $I=X_\omega$ is an admissible subgroup containing $U$. We show that $I$ violates \ref{C1} or \ref{C2} unless $X \in \mathscr{E}_2$. Let \mbox{$P_J=U_JL_J$} be the smallest standard parabolic subgroup containing $I$, as in Lemma~\ref{l:parabolic}, so that $O^{p'}(L_J) \le I$ and $v_2([X:I]) \ge v_2([X:P_J])$.

\emph{The case $J=\emptyset$.} Then $P_J=B$ and $v_2([X:I]) \ge v_2([X:B])$. By Table~\ref{tab:parabolic}, $v_2([X:B]) \ge 2$, contradicting \ref{C1}, unless $X$ is $\psl{2}{q}$, $\psl{3}{q}$, $\mr{PSU}_3(q)$ or~${}^2G_2(q)$. For these four groups, $v_2([X:B])=v_2(q+1)$. Now, $v_2(q+1) \ge 2$ for ${}^2G_2(q)$, as $q \equiv 3 \; (8)$. So \ref{C1} is contradicted unless $X$ is $\psl{2}{q}$, $\psl{3}{q}$ or $\mr{PSU}_3(q)$ with $q \equiv 1 \; (4)$. For $X = \psl{2}{q}$, this gives $q \equiv 1 \; (8)$ since $X \notin \mathscr{P}$. Hence, $X \in \mathscr{E}_2$.

\emph{The case $J \neq \emptyset$.} Let $L_1,\dots,L_k$ be the components of $L_J$, that is, the subgroups generated by the root subgroups of the connected components of $J$. Then $O^{p'}(L_J)=L_1\cdots L_k$ \cite[Theorem~2.6.5]{gls3}, so $N=U_JL_1\cdots L_k$ is a normal subgroup of~$P_J$, and \mbox{$N \le I$} by Lemma~\ref{l:parabolic}; hence $N \nrm I$. By \ref{C3}, $I$ has at most one nonabelian composition factor, which is $\mr{A}_6$ or $\mr{A}_7$, and hence so has its normal subgroup $N$. As $U_J$ is a $p$-group and the components commute, each nonsolvable component $L_i$ gives the composition factor $L_i/Z(L_i)$ of $N$. So at most one component is nonsolvable, and its central quotient is $\mr{A}_6$ or $\mr{A}_7$. Each component is a central quotient of a simply-connected finite group of Lie type in characteristic $p$, possibly twisted and defined over an extension field of $\F_q$. By a theorem of Tits \cite[Theorem~24.17]{mt11}, such a group is perfect, and hence quasisimple, except for $\sl{2}{3}$ and ${}^2G_2(3)$ when $p$ is odd. Since ${}^2G_2(q)$ has BN-rank $1$, it has no proper Levi subgroup with a component of type ${}^2G_2$, and no other group in $\mathscr{L}$ has such a component; so a solvable component is $\sl{2}{3}$ or its central quotient $\psl{2}{3} \cong \mr{A}_4$, and requires $q=3$. A nonsolvable component has central quotient $\mr{A}_6$, since $\mr{A}_7$ is not a group of Lie type in odd characteristic; as $\mr{A}_6 \cong \psl{2}{9} \cong \mr{P\Omega}^-_4(3)$, this requires $q \in \{3,9\}$. So $q \in \{3,9\}$, and every component of $L_J$ is $\sl{2}{3}$ or $\mr{A}_4$, except for at most one, which has central quotient $\mr{A}_6$. Table~\ref{tab:parabolic} gives the minimum of $v_2([X:P_J])$ over the nonempty sets $J$ with this property. If this minimum is at least $2$, then $4$ divides $[X:I]$, contradicting \ref{C1}. The minimum is $1$ only for $\psl{n}{3}$ with $4 \le n \le 7$ and for $G_2(9)$ and ${}^3D_4(9)$. Then $[X:I]$ is even. For $\psl{n}{3}$, the components of $L_J$ are block-diagonal subgroups $\sl{2}{3}$, which embed in $X$, so the Sylow $2$-subgroups of $I$ contain $Q_8$ and are nonabelian; for $G_2(9)$ and ${}^3D_4(9)$, a component $\sl{2}{9}$ lies in $I$, so $I$ is nonsolvable. Both contradict \ref{C2}. The minimum is $0$ only for $\psl{3}{3} \in \mathscr{E}_1$, which is excluded, and for $\psl{3}{9}$, which lies in $\mathscr{E}_2$. So the case $J \neq \emptyset$ gives no group outside $\mathscr{E}_2$.
\end{proof}

\phantomsection\label{ss:dimbound}Finally, we show that an admissible affine set does not exist for the groups in \mbox{$\mathscr{L} \setminus (\mathscr{E}_1 \cup \mathscr{P})$} by comparing lower bounds for the minimal degree of a projective representation of $X$ in cross characteristic with Lemma~\ref{l:dimbound}.

\begin{proposition}\label{p:evencross}
The group $X$ is not in $\mathscr{L} \setminus (\mathscr{E}_1 \cup \mathscr{P})$.
\end{proposition}

\begin{proof}
Suppose that $X \in \mathscr{L} \setminus (\mathscr{E}_1 \cup \mathscr{P})$. By Proposition~\ref{p:tori}, $r \neq p$, and $X$ is not $\psl{2}{q}$ with $q$ even or ${}^2B_2(q)$. If $p$ is odd, then $X \in \mathscr{E}_2$ by Proposition~\ref{p:oddcross}, and $r$ is odd by Proposition~\ref{p:tori}. If $p=2$, then $r$ is odd since $r \neq p$. Since $\Lambda$ is faithful, $\Lambda \otimes_{\F_r} \q{\F}_r$ has a nontrivial absolutely irreducible constituent, so $\dim_{\F_r} \Lambda$ is at least the minimal degree $e(X)$ of a nontrivial irreducible projective representation of $X$ in characteristic $r$. Lower bounds for $e(X)$ are due to Landazuri and Seitz \cite{ls74} and Seitz and Zalesskii \cite{sz93}, and are collected in \cite[Theorem~5.3.9 and Table~5.3.A]{kllieb90}. Lemma~\ref{l:dimbound} gives $e(X) \le \alpha_2(X) \log_r |X|$ with $r \ge 3$ ($r \ge 5$ if $p=3$), where $\alpha_2(X)$ is the maximum, over the involutions $t \in X$, of the minimal number $\alpha(t)$ of conjugates of $t$ that generate $X$. Guralnick and Saxl give upper bounds for $\alpha_2(X)$ that, for groups of Lie type of a given type, do not depend on $q$ \cite[Lemma~3.1, Theorems~4.1 and~5.1]{gs03}. With these bounds, the inequality fails unless $X$ is one of the $23$ groups in the column $q<q_0$ of Table~\ref{tab:ineq} in Appendix~\ref{a:A4}. These groups are eliminated individually in Appendix~\ref{a:A4}.\end{proof}

We can now prove Theorem~\ref{t:affine}.

\begin{proof}[Proof of Theorem~\ref{t:affine}]
Let $\Omega$ be an admissible affine $X$-set over $\Lambda$. By Lemma~\ref{l:rankcut}, $X$ is isomorphic to $\mr{A}_n$ with $5 \le n \le 17$, to a sporadic group, to the Tits group, or to a group in $\mathscr{L}$. By Proposition~\ref{p:computer}, $X$ is not an alternating group $\mr{A}_n$ with $n \ge 6$, a sporadic group, the Tits group, or a group in $\mathscr{E}_1$. Hence, $X \in \mathscr{L} \setminus \mathscr{E}_1$, since $\mr{A}_5 \cong \psl{2}{5} \in \mathscr{L}$. If $X \in \mathscr{P}$, then $q \equiv 5 \; (8)$ and $r \neq p$ by Proposition~\ref{p:PSL35}, which is the conclusion of the theorem. Otherwise, $X \in \mathscr{L} \setminus (\mathscr{E}_1 \cup \mathscr{P})$, which is impossible by Proposition~\ref{p:evencross}.
\end{proof}

\begin{remark}\label{r:A5}
The affine action alone does not rule out $\psl{2}{q}$ with $q \equiv 5 \; (8)$. For example, a computation in GAP shows that $\mr{A}_5 \cong \psl{2}{5}$ has admissible affine sets for $r=2$ and for $r=3$. We do not use this computation. Instead, we rule out these groups in a minimal counterexample by character theory, in Section~\ref{s:proofA}.
\end{remark}

\section{Proofs of the main results, and examples}\label{s:proofA}

In a minimal counterexample, Theorems~\ref{t:reduction} and~\ref{t:affine} leave only the possibility that $G/S \cong \psl{2}{q}$ with $q \equiv 5 \; (8)$, where $K/Z$ is not a $p$-group; see the proof of Theorem~\ref{t:main} below. By Remark~\ref{r:A5}, the affine action of $G/S$ does not rule out these groups, so we eliminate them using character theory.

\begin{proposition}\label{p:A5}
Let $(G,Z,\theta,K)$ be a minimal configuration. Then $\q{G}=G/S$ is not isomorphic to $\psl{2}{q}$ with $q \equiv 5 \; (8)$.
\end{proposition}

\begin{proof}
Suppose that $\q{G} \cong \psl{2}{q}$, where $q=p^f \equiv 5 \; (8)$, so that $p$ and $f$ are~odd. By Theorem~\ref{t:reduction}, $\Omega$ is an admissible affine $\q{G}$-set over the faithful irreducible module~$\Lambda$. Since the orbit sizes of $\q{G}$ on $\Omega$ sum to $|\Lambda|$ by Lemma~\ref{l:affine}(a), which is a power of $r \neq p$ by Theorem~\ref{t:affine}, some $\rho \in \Omega$ has a stabilizer $\q{I}=I_{\q{G}}(\rho)$ of index coprime to~$p$. We also claim that $p \nmid |S/Z|$. Otherwise, the Sylow $p$-subgroup of the nilpotent group $S/Z$ is normal in $G/Z$, so it contains a minimal normal subgroup $K'/Z$ of~$G/Z$. Then $(G,Z,\theta,K')$ is a minimal configuration with $r=p$, contradicting the above.

The subgroup $\q{I}$ contains a Sylow $p$-subgroup $\q{U}$ of $\q{G}$, which is elementary abelian of order~$q$. By \cite[Tables 8.1, 8.2]{BHRD13}, the only maximal subgroups of $\q{G}$ of order divisible by $q$ are the Borel subgroups, so $\q{I} \le \q{B} = \Norm{\q{G}}{\q{U}}$. By \cite[Theorem~2.8.2(i)]{go80}, $\q{B}$ is a Frobenius group with abelian kernel $\q{U}$ and cyclic complement of order $(q-1)/2$, which is even. Since $[\q{G}:\q{B}] = q+1 \equiv 6 \; (8)$ and $\q{I}$ is admissible by \hyperref[step:6]{Step~6} in the proof of Theorem~\ref{t:reduction}, the index $[\q{B}:\q{I}]$ is odd by \ref{C1}, so $\q{I}$ contains an involution~$\bar{t}$. As $|\q{U}|$ is odd, $\bar{t} \notin \q{U}$, so $\bar{t}$ acts fixed-point-freely on $\q{U}$. Hence, $u \mapsto u^{-1}u^{\bar{t}}$ is an injective, and therefore surjective, map of the abelian group $\q{U}$ to itself, and $\bar{t}$ inverts every element of its image; that is, $\bar{t}$ inverts $\q{U}$. Let $I$ and $U$ be the preimages of $\q{I}$ and $\q{U}$ in $G$, and let $t \in I$ map to~$\bar{t}$. Then $t$ inverts $U/S \cong \q{U}$. Moreover, $I/U$ is cyclic, so $tU$ is its unique involution.

Since $[\q{G}:\q{I}]$ is even, every $\chi \in \Irr{I|\rho}$ has odd degree. We claim that every $\psi \in \Irr{U|\rho}$ is $t$-invariant. Otherwise, $I_I(\psi)/U$ does not contain the unique involution of~$I/U$, so $I_I(\psi)/U$ has odd order and $[I:I_I(\psi)]$ is even. By the Clifford correspondence, every $\chi \in \Irr{I|\psi} \subseteq \Irr{I|\rho}$ then has even degree, a contradiction.

Now, $\Irr{U|\rho}$ is closed under multiplication by $\Irr{U/S}$, and $t$ inverts every \mbox{$\alpha \in \Irr{U/S}$}, since $t$ inverts $U/S$. Hence, for $\psi \in \Irr{U|\rho}$ and $\alpha \in \Irr{U/S}$, we have $\psi\alpha = (\psi\alpha)^t = \psi\alpha^{-1}$, so $\psi = \psi\alpha^2$. As $|U/S|=q$ is odd, $\alpha \mapsto \alpha^2$ is a bijection of $\Irr{U/S}$, so $\psi = \psi\beta$ for every $\beta \in \Irr{U/S}$. For $u \in U \setminus S$, choosing $\beta$ with $\beta(u) \neq 1$ shows that $\psi(u)=0$. Thus, $\psi$ vanishes on $U \setminus S$, and so $[\psi_S,\psi_S] = [U:S]\,[\psi,\psi] = q$.

Finally, $[S:K]$ is coprime to $p$ and $U/S$ is a $p$-group, so some $\eta \in \Irr{S|\rho}$ is $U$-invariant by \cite[Theorem 13.31]{is76}. Let $\psi \in \Irr{U|\eta} \subseteq \Irr{U|\rho}$. By Clifford's theorem, $\psi_S = e\eta$ for some integer $e$, so $q = [\psi_S,\psi_S] = e^2$. This is impossible, since $q=p^f$ with $f$ odd.
\end{proof}

We can now prove the main results of this paper.

\begin{proof}[Proof of Theorem~\ref{t:main}]
Suppose that Theorem~\ref{t:main} is false. By Theorem~\ref{t:reduction}, there is a minimal configuration $(G,Z,\theta,K)$, and we use the notation $\Omega$, $\Lambda$ and $\q{G}$ of Definition~\ref{d:minconf}. Let $r$ be the prime such that $K/Z$ is an elementary abelian $r$-group. By Theorem~\ref{t:reduction}, $\q{G}$ and $\Lambda$ satisfy the assumptions of Theorem~\ref{t:affine}, and $\Omega$ is an admissible affine $\q{G}$-set over $\Lambda$, so $\q{G} \cong \psl{2}{q}$ with $q \equiv 5 \; (8)$ by Theorem~\ref{t:affine}. This contradicts Proposition~\ref{p:A5}.
\end{proof}

\begin{proof}[Proof of Corollary~\ref{c:GW}]
Let $I = I_G(\theta)$. By the Clifford correspondence, $\psi^G \in \Irr{G|\theta}$ for every $\psi \in \Irr{I|\theta}$, and $\psi^G(1)/\theta(1) = [G:I]\,\psi(1)/\theta(1)$, so this number is not divisible by $4$. Hence, the character triple $(I,N,\theta)$ satisfies the hypothesis of Theorem~\ref{t:main}. By Theorem~\ref{t:main} and Lemma~\ref{l:two}\ref{l:dl3}, the Sylow $2$-subgroups of $I/N$ have derived length at most $3$. If $[G:I]$ is odd, these are Sylow $2$-subgroups of $G/N$, and we are done. Otherwise, $v_2([G:I])=1$, so $\psi(1)/\theta(1)$ is odd for all $\psi \in \Irr{I|\theta}$, and the Sylow $2$-subgroups of $I/N$ are abelian by Lemma~\ref{l:two}\ref{l:odd}. They have index $2$ in the Sylow $2$-subgroups of $G/N$, which therefore have derived length at most $2$.
\end{proof}

Theorem~\ref{t:main} describes only $G/S$. In Lewis's theorem~\cite{Le07}, the case $Z=1$, the group splits as $G=\mr{A}_7 \times S$. The following example shows that $G/Z$ need not split as a direct product of $G/S$ and $S/Z$ in general, and that the bound in Corollary~\ref{c:GW} is attained, even in the block-theoretic form of Question~\ref{q:height}.

\begin{example}\label{ex:sharp}
Let $V=\F_2^4$ be the natural module of $\mr{Sp}_4(2)' \cong \mr{A}_6$, let $3{\cdot}\mr{A}_6$ act on $V$ through $\mr{A}_6$, and let $G = V \rtimes 3{\cdot}\mr{A}_6$, of order $17280$. Then $Z = \Zen{G} \cong C_3$ is the center of $3{\cdot}\mr{A}_6$; let $\theta \in \Irr{Z}$ be faithful. A computation in GAP shows that $\chi(1)/\theta(1)$ is not divisible by $4$ for all $\chi \in \Irr{G|\theta}$, while the Sylow $2$-subgroups of $G/Z \cong 2^4{:}\mr{A}_6$ have derived length $3$. Moreover, $S/Z \cong V$, and $G/S \cong \mr{A}_6$ acts nontrivially on $V$, so $G/Z$ is not a direct product of $G/S$ and $S/Z$.

A computation in GAP shows that every $2$-block of $G$ containing a character of $\Irr{G|\theta}$ has full defect, so its defect groups are the Sylow $2$-subgroups of $G$, which have derived length $3$, and all its characters have height at most $1$. Thus, if the answer to Question~\ref{q:height} is positive, then the bound $3$ there is best possible.
\end{example}

\noindent \textbf{Acknowledgements.} The author thanks Hung Tong-Viet for suggesting this problem while the author was a graduate student at Binghamton University.

\, \\
\noindent \textbf{Statement on use of AI.} An earlier 31-page version of this paper, written without AI and available on the author's website, proved the almost simple case, reduced the problem to a simple group acting with restricted point stabilizers on a set of characters of prime-power size over the invariant character, and eliminated all simple groups except those of Lie type with nonabelian Sylow $2$-subgroups, where it had partial results in small dimension. Claude (Anthropic) completed the proof: it simplified the reduction, treated these groups of Lie type, wrote and ran the computations in Appendix A, checked the tables, arguments and citations, and suggested wording. The author has checked every argument, computation and reference, and is responsible for the content.

\appendix

\section{Computations}\label{a:computations}

All computations were carried out in GAP~4.15.1 \cite{GAP4} with the packages \textsf{CTblLib}, \textsf{TomLib} and \textsf{AtlasRep}, and in Python~3 with \textsf{sympy}. The code is in the files \texttt{computations.g} and \texttt{computations.py}, which are in the ancillary files of the arXiv version of this paper.

\subsection{Derived lengths (Lemma~\ref{l:rankcut} and Proposition~\ref{p:computer})}\label{a:A1}

For $\mr{A}_n$, the Sylow $2$-subgroups have derived length $2$ for $n \in \{8,9\}$, $3$ for $10 \le n \le 17$ and $4$ for $n=18$; since $\mr{A}_{18} \le \mr{A}_n$ for $n \ge 18$, this gives $n \le 17$ in Lemma~\ref{l:rankcut}.

The Sylow $2$-subgroups of $Q_8 \wr \mr{S}_4$, of $(Q_8\wr\mr{S}_5)/\gen{-1}$ and of $2^{10}{:}\mr{A}_{11}$ have derived length $4$, while those of $Q_8 \wr \mr{S}_3$ and of the group $2^7{:}\mr{S}_8$ of signed permutation matrices of determinant $1$ have derived length $3$. The Sylow $2$-subgroups of $\mr{Sp}_{10}(2)$, $\Omega^\pm_{12}(2)$ and $\mr{SU}_9(2)$ have derived length $4$.

For $F_4(q)$ with $q$ odd, we use the subgroup $\mr{Spin}_9(q)$ \cite{cr23}. The group $2^8{:}\mr{A}_9$ of even sign changes and even permutations of an orthonormal basis lies in $\Omega_9(q)$, as in the proof of Lemma~\ref{l:rankcut}. Let $P$ be the preimage in $\mr{Spin}_9(q)$ of a Sylow $2$-subgroup of~$2^8{:}\mr{A}_9$. It is generated by elements of the Clifford algebra with coefficients in $\mathbb{Z}[\tfrac12]$, so $P$ does not depend on $q$. A computation in GAP with $q=3$ shows that $P$ has order $2^{15}$ and derived length $4$. Hence a Sylow $2$-subgroup of $F_4(q)$ has derived length at least $4$ for every odd $q$. For $q=2$, we used the permutation representation of $F_4(2)$ of degree $69888$ in \cite{onlineatlas} and calculated that its Sylow $2$-subgroups have derived length~$4$.

For ${}^2F_4(q)$ with $q=2^{2n+1} \ge 8$, let $\vartheta=2^n$, and let $\alpha_i(t)$, for $1 \le i \le 12$ and $t \in \F_q$, be the elements of a Sylow $2$-subgroup $U$ satisfying the commutator relations of \cite[Table~1]{hh09}. Let $U_i = \{\alpha_i(t) \mid t \in \F_q\}$, and let $N=U_9U_{10}U_{11}U_{12}$, a normal subgroup of~$U$. Choose $u \in \F_q \setminus \F_2$, and put $a=u+u^{2\vartheta}$, which is nonzero because the fixed field of $x \mapsto x^{2\vartheta}$ is $\F_{2^{\gcd(n+1,2n+1)}}=\F_2$. Then $[\alpha_1(1),\alpha_1(u)]=\alpha_2(a)$, and the commutators $e_1=[\alpha_1(1),\alpha_3(1)]$ and $e_u=[\alpha_1(1),\alpha_3(u)]$ lie in $\alpha_4(1)\,U_5U_7U_{11}U_{12}$ and $\alpha_4(u)\,U_5U_7U_{11}U_{12}$, respectively. The relations give $x=[\alpha_2(a),e_1] \in \alpha_7(a)\,U_{11}U_{12}$ and $y=[e_1,e_u] \equiv [\alpha_4(1),\alpha_4(u)] = \alpha_8(a)$ modulo $N$, and $x,y \in U''$. Since $U_7$ commutes with $N$, and $U_{11}U_{12}$ commutes with $U_8N$, we obtain \mbox{$[x,y]=[\alpha_7(a),\alpha_8(a)]=\alpha_{12}(a^2) \neq 1$}. Hence $U''' \neq 1$, and $U$ has derived length at least $4$.

\emph{Groups in Proposition~\ref{p:computer}.} The Sylow $2$-subgroups have derived length $3$ for $\mr{HN}$, $\mr{ON}$, $\mr{M}_{24}$, $\mr{J}_2$ and ${}^2F_4(2)'$ \cite[Table~1]{coss25}. The Sylow $2$-subgroups of $2{\cdot}\mr{A}_{11}$ map onto those of $\mr{A}_{11}$, which have derived length $3$, and those of $2^5{\cdot}\mr{L}_5(2)$ map onto those of $\mr{L}_5(2)$, which are unitriangular of derived length $\lceil \log_2 5\rceil = 3$. Hence the Sylow $2$-subgroups of $\mr{J}_4$, $\mr{Suz}$, $\mr{Th}$ and $\mr{Ly}$ have derived length at least $3$, since these groups contain $\mr{M}_{24}$, $\mr{J}_2$, $2^5{\cdot}\mr{L}_5(2)$ and $2{\cdot}\mr{A}_{11}$, respectively \cite{onlineatlas}. For the other groups in Table~\ref{tab:computer}, we computed the derived length in GAP. It is $3$ for $\mr{A}_n$  ($10 \le n \le 17$), $\mr{M}_{22}$, $\mr{M}_{23}$, $\mr{J}_3$, $\mr{HS}$, $\mr{McL}$, $\mr{He}$ and $\mr{Co}_3$, and for $\mr{PSU}_4(3)$, $\mr{PSU}_5(2)$, $\mr{PSp}_6(2)$, $\mr{PSp}_8(2)$, $\Omega_7(3)$ and $\mr{P\Omega}^+_8(3)$. It is at most~$2$ for the remaining groups.

\subsection{Groups treated by computer (\texorpdfstring{\hyperref[step:7]{Step~7}}{Step 7} and Proposition~\ref{p:computer})}\label{a:A3}
By Appendix~\ref{a:A1}, $\delta=0$ for $\mr{A}_n$ with $10 \le n \le 17$, for the sporadic groups other than $\mr{M}_{11}$, $\mr{M}_{12}$ and $\mr{J}_1$, for ${}^2F_4(2)'$, and for $\mr{PSU}_4(3)$, $\mr{PSU}_5(2)$, $\mr{PSp}_6(2)$, $\mr{PSp}_8(2)$, $\Omega_7(3)$ and $\mr{P\Omega}^+_8(3)$. For the other groups, $\delta=1$.

\emph{Maximal subgroups.} For each $X$, Table~\ref{tab:computer} lists the primes dividing $[X:M]$ for every maximal subgroup $M$ of $X$ with $v_2([X:M]) \le \delta$. They were computed from the orders of the maximal subgroups in the package AtlasRep \cite{atlasrep} of GAP \cite{GAP4}; for the alternating groups, we used the function \texttt{MaximalSubgroupClassReps} of GAP instead. For the groups marked $\ddagger$, this list is the entry before the arrow, and the entry after the arrow lists the primes dividing the index of every admissible subgroup reached by the descent in Proposition~\ref{p:computer}. In the descent, every subgroup $J$ is tested for \ref{C1}--\ref{C3} directly, using the $2$-adic valuation of $[X:J]$, solvability, the Sylow $2$-subgroups and the quotient of $J$ by its solvable radical. For these groups, we constructed $X$ in GAP as $\mr{A}_n$ or $\mr{S}_n$, from the table of marks library ($\mr{McL}$ and $G_2(3)$), and as permutation groups (the others).

\begin{table}[ht]
\centering\small
\captionindent=0pt
\begin{tabular}{ll|ll|ll}
$X$ & primes & $X$ & primes & $X$ & primes \\ \hline
$\mr{A}_6^{\ddagger}$ & $\emptyset \to 5$ & $\mr{M}_{11}$ & $11$ & $\psl{3}{3}$ & $13$ \\
$\mr{A}_7^{\ddagger}$ & $\emptyset \to 7$ & $\mr{M}_{12}$ & $3,11$ & $\psl{3}{4}$ & $3,7$ \\
$\mr{A}_8$ & $5$ & $\mr{M}_{22}$ & $7,11$ & $\mr{PSU}_3(3)$ & $3,7$ \\
$\mr{A}_9^{\ddagger}$ & $3 \to 3,5,7$ & $\mr{M}_{23}$ & $23$ & $\mr{PSU}_3(5)^{\ddagger}$ & $\emptyset \to 7$ \\
$\mr{A}_{10}$ & $3,5$ & $\mr{M}_{24}$ & $11,23$ & $\mr{PSU}_4(3)$ & $3,7$ \\
$\mr{A}_{11}$ & $11$ & $\mr{J}_1$ & $19$ & $\mr{PSU}_5(2)$ & $3,11$ \\
$\mr{A}_{12}$ & $3,5,11$ & $\mr{J}_2$ & $3,5,7$ & $\mr{PSp}_4(3)^{\ddagger}$ & $3 \to 3,5$ \\
$\mr{A}_{13}$ & $13$ & $\mr{J}_3$ & $3,17,19$ & $\mr{PSp}_6(2)^{\ddagger}$ & $3 \to 3,5,7$ \\
$\mr{A}_{14}$ & $7,13$ & $\mr{HS}$ & $3,5,11$ & $\mr{PSp}_8(2)$ & $3,5,17$ \\
$\mr{A}_{15}^{\ddagger}$ & $\emptyset \to 3,5,7,11,13$ & $\mr{McL}^{\ddagger}$ & $5 \to 3,5,11$ & $\Omega_7(3)$ & $3,13$ \\
$\mr{A}_{16}$ & $3,5,11,13$ & $\mr{He}$ & $5,7,17$ & $\mr{P\Omega}^+_8(3)$ & $3,13$ \\
$\mr{A}_{17}$ & $17$ & $\mr{Co}_3$ & $3,5,11,23$ & $G_2(3)^{\ddagger}$ & $3 \to 3,7,13$ \\
$\mr{S}_6^{\ddagger}$ & $\emptyset \to 3,5$ & $\mr{J}_4$ & $11,29,31,37,43$ &  &  \\
$\mr{PGL}_2(9)^{\ddagger}$ & $\emptyset \to 5$ & $\mr{Suz}$ & $3,5,7,11,13$ &  &  \\
$\mr{Aut}(\mr{A}_6)^{\ddagger}$ & $\emptyset \to 3,5$ & $\mr{ON}$ & $3,7,11,19,31$ &  &  \\
$\mr{S}_7^{\ddagger}$ & $\emptyset \to 7$ & $\mr{HN}$ & $3,5,11,19$ &  &  \\
 &  & $\mr{Ly}$ & $5,31,37,67$ &  &  \\
 &  & $\mr{Th}$ & $3,5,7,13,19$ &  &  \\
 &  & ${}^2F_4(2)'$ & $3,5,13$ &  &  \\
\end{tabular}
\caption{The primes dividing the index of every maximal subgroup $M$ with $v_2([X:M]) \le \delta$, for the alternating groups and the groups of Step~7 (left), the sporadic groups and the Tits group (middle), and the other groups in $\mathscr{E}_1$ (right). For the groups marked $\ddagger$, no prime or a single prime remains, and the entry after the arrow lists the primes dividing the index of every admissible subgroup reached by the descent.}\label{tab:computer}
\end{table}
A single prime $s$ remains for $\mr{A}_8$, $\mr{A}_{11}$, $\mr{A}_{13}$, $\mr{A}_{17}$, $\mr{M}_{11}$, $\mr{M}_{23}$, $\mr{J}_1$ and $\psl{3}{3}$ and, after the descent, for $\mr{A}_6$, $\mr{A}_7$, $\mr{S}_7$, $\mr{PGL}_2(9)$ and $\mr{PSU}_3(5)$. In each case except $\mr{A}_6$ and $\mr{PGL}_2(9)$, $r=s$ is excluded by Lemma~\ref{l:criteria}(b), using a maximal subgroup $M$ of order prime to $s$ that is not admissible: $M=2^3{:}\psl{3}{2}$ in $\mr{A}_8$; $\mr{A}_{n-1}$ in $\mr{A}_n$ for $n=11,13,17$; $\mr{M}_{22}$ in $\mr{M}_{23}$; $\mr{S}_5$ in $\mr{A}_7$; $\mr{S}_6$ in $\mr{S}_7$; and $2{\cdot}\mr{A}_5{.}2$ in $\mr{PSU}_3(5)$. For these, $M/\mr{Sol}(M)$ is nontrivial and not isomorphic to $\mr{A}_6$, $\mr{A}_7$ or $\mr{M}_{10}$, which contradicts~\ref{C3}. In $\mr{M}_{11}$, $\mr{J}_1$ and $\psl{3}{3}$, we take $M=\mr{S}_5$, $\psl{2}{11}$ and $\mr{S}_4$ of index $66$, $266$ and $234$, which are twice an odd number, and $M$ is not solvable, respectively has nonabelian Sylow $2$-subgroups, contradicting~\ref{C2}. For $\mr{A}_6$ and $\mr{PGL}_2(9)$ with $r=5$, no such subgroup exists, but the inequality of Lemma~\ref{l:counting}(b) with $Y=X$  fails for every nontrivial irreducible $\F_5 \mr{A}_6$- and $\F_5 \mr{PGL}_2(9)$-module.

\subsection{Maximal overgroups of tori (Proposition~\ref{p:tori})}\label{a:tori}
Let $X \in \mathscr{L} \setminus (\mathscr{E}_1 \cup \mathscr{P})$, and let $\til{X}$ be the quasisimple group in \cite{BHRD13} of which $X$ is the central quotient. We write $\Phi_k$ for the $k$-th cyclotomic polynomial evaluated at $q$; and, for $q$ odd, $a=v_2(q-1)$ and $b=v_2(q+1)$.

\emph{Plan.} For each $X$ we choose a subgroup $T$ and show that every maximal overgroup $M$ of $T$ is in Table~\ref{tab:overgroups} or has index divisible by $4$; in the latter case, $4$ divides the index of every subgroup of $M$, so no subgroup of $M$ is admissible by~\ref{C1}. Then we show that no $M$ in Table~\ref{tab:overgroups} contains an admissible subgroup that contains $T$. In the table, $\til{M}\le\til{X}$ is as in \cite{BHRD13}; it contains $\Zen{\til{X}}$, and $M$ denotes its image in $X$, so $[X:M]=[\til{X}:\til{M}]$. Similarly, $\til{T}\le\til{X}$ denotes a subgroup with image~$T$. For Proposition~\ref{p:tori}, the choices must also satisfy: (T1) $|T|$ is prime to $p$ (except for $T=D_{2(q-1)}$ in $\psl{2}{q}$ with $q$ even, where we only use that $r$ divides $|T|$); (T2) $|T|$ is odd if $X \in \mathscr{E}_2$; (T3) for $\psl{2}{q}$ with $q$ even and for ${}^2B_2(q)$, there are two choices with coprime orders.

\emph{Singer-type groups.} Let $X$ be $\psl{n}{q}$ with $3 \le n \le 8$, $\mr{PSU}_n(q)$ with $n \in \{3,5,7\}$, $\mr{PSp}_{2m}(q)$ with $m \in \{2,3,4\}$, or $\mr{P\Omega}^-_{2m}(q)$ with $m \in \{4,5\}$. We choose $T$ to be the image in $X$ of a Singer subgroup $\til{T}$ of $\til{X}$; the order of $\til{T}$ is given in~\cite[Table~1]{be00}. Then $|T|$ divides $|\til{T}|$, which is prime to $p$, and $|\til{T}|=q^2 \pm q+1$ is odd for $\psl{3}{q}$ and $\mr{PSU}_3(q)$; so (T1) and (T2) hold. By \cite[Main Theorem]{be00}, a maximal overgroup of $T$ is (i) a member of Aschbacher's class $\mathcal{C}_3$ of extension field subgroups; or (ii) for $X=\mr{PSp}_{2m}(q)$ with $q$ even, the group $\mr{SO}^-_{2m}(q)$ of order $2|\Omega^-_{2m}(q)|$, in class $\mathcal{C}_8$; or (iii) $X \in \mathscr{E}_1$. The members of $\mathcal{C}_3$ are listed in the tables of \cite{BHRD13} cited in Table~\ref{tab:overgroups}. We omit $\mr{GU}_2(q).2<\mr{Sp}_4(q)$, $\mr{GU}_4(q).2<\mr{Sp}_8(q)$, and $\Omega_5(q^2).2$ and $2\times\Omega_5(q^2).2$ in $\Omega^-_{10}(q)$, which do not contain $\til{T}$: for $2m \in \{4,8,10\}$, a primitive prime divisor $r$ of $q^{2m}-1$ (see below) divides $q^m+1$, hence $|\til{T}|$, but divides neither $|\mr{GU}_m(q).2|$ for $m$ even nor $|\Omega_5(q^2)|$, which divides $q^8(q^4-1)(q^8-1)$.

\emph{Groups with a primitive prime divisor.} A primitive prime divisor (ppd) of $x^e-1$ is a prime dividing $x^e-1$ but not $x^i-1$ for $1 \le i < e$. It is congruent to $1$ modulo~$e$, and exists by Zsigmondy's theorem \cite{zs92} unless $(x,e)=(2,6)$ or $e=2$. In all cases of this section, $e$ is at least every prime divisor of $|\Zen{\til{X}}|$, so a ppd $r$ of $q^e-1$ does not divide $|\Zen{\til{X}}|$, and a subgroup of $\til{X}$ and its image in $X$ have the same $r$-part of their orders. For $\mr{PSU}_d(q)$ with $d \in \{4,6,8\}$, we choose $\til{T}$ to be a Singer subgroup of $\mr{SU}_{d-1}(q)<\mr{SU}_d(q)$, of order $(q^{d-1}+1)/(q+1)$; for $\Omega_{2m+1}(q)$ with $q$ odd and $m \in \{3,4\}$ a Singer subgroup of $\Omega^-_{2m}(q)<\Omega_{2m+1}(q)$, of order $(q^m+1)/(2,q+1)$; for $\mr{P\Omega}^+_{10}(q)$, a Singer subgroup of $\Omega^-_8(q)<\Omega^+_{10}(q)$, of order $(q^4+1)/(2,q+1)$; and for $\mr{P\Omega}^+_8(q)$, the product of Singer subgroups of the two factors of $\Omega^-_4(q) \times \Omega^-_4(q) < \Omega^+_8(q)$, so $\til{T} \cong C^2_{(q^2+1)/(2,q+1)}$. In each case $|T|$ is prime to $p$ and divisible by $r$, respectively by~$r^2$ for $\mr{P\Omega}^+_8(q)$, where $r$ is a ppd of $q^e-1$ with $e=2(d-1)$, $2m$, $8$, $4$ (it exists, since $(q,e)=(2,6)$ occurs only for $\mr{PSU}_4(2) \cong \mr{PSp}_4(3) \in \mathscr{E}_1$); so the order of a maximal overgroup $M$ of $T$ is divisible by $|T|$, in particular by $r$, respectively $r^2$. If $|M|$ is not bounded independently of $q$, then it is a power of $q_0$ times values of cyclotomic polynomials at $q_0$ and a constant prime to $r$, where $q=q_0^s$ with $s=1$ unless $M$ is a subfield subgroup over $\F_{q_0}$; as $r$ is a ppd of $q_0^{es}-1$, it divides $|M|$ only if $\Phi_{es}(q_0)$ does. By the orders in the tables of \cite{BHRD13} cited in Table~\ref{tab:overgroups}, and in the class $\mathscr{S}$ tables \cite[Tables~8.27, 8.59, 8.67]{BHRD13}, this leaves only the rows of Table~\ref{tab:overgroups}, the maximal subgroups of bounded order, treated below, and, for $\mr{P\Omega}^+_8(q)$, the subfield subgroups $\Omega^-_8(q_0)$ and ${}^3D_4(q_0)$ with $q=q_0^2$, $q_0^3$. For these, $\Phi_{es}(q_0)$ divides $|M|$ once, while $|T|_r=|\Phi_{es}(q_0)|_r^2$, so $T \not\le M$. 

\emph{The groups $\psl{2}{q}$.} For $q$ odd, let $\epsilon=\pm1$ with $q \equiv \epsilon \; (4)$. We choose $T=C_{(q+\epsilon)/2}$; its order is odd, prime to~$p$, and at least $9$, since $q \ne 7,9$ ($\psl{2}{7} \cong \psl{3}{2}$ and $\psl{2}{9} \cong \mr{A}_6 \in \mathscr{E}_1$). For $q$ even, we choose $T_1=C_{q+1}$ and $T_2=D_{2(q-1)}$, of coprime orders; this gives (T3). The maximal overgroups, found from \cite[Tables 8.1, 8.2]{BHRD13}, are in Table~\ref{tab:overgroups}.

\emph{Suzuki and Ree groups.} Let $X={}^2B_2(q)$ with $q=2^{2e+1} \ge 8$ and $s=\sqrt{2q}$. By \cite[Table 8.16]{BHRD13}, $X$ has subgroups $(q+\delta s+1){:}4$ for $\delta=\pm1$, each the normalizer of a cyclic subgroup $T_\delta$ of order $m_\delta=q+\delta s+1$. We choose $T=T_\delta$, for either sign; $|T|$ is prime to $p$, and $m_1,m_{-1}$ are coprime (odd, with product $q^2+1$), which gives~(T3). By Table~8.16, the maximal subgroups other than $T_\delta{:}4$ and $\mr{Sz}(q_0)$, with $q=q_0^\ell$, $\ell$ an odd prime and $q_0 \ge 8$, have order prime to $m_\delta$, and $m_\delta$ does not divide $|\mr{Sz}(q_0)|=q_0^2(q_0^2+1)(q_0-1)$: being prime to $q_0(q_0-1)$, it would divide $q_0^2+1 \le q^{2/3}+1<m_\delta$. Let $X={}^2G_2(q)$ with $q=3^{2e+1} \ge 27$, $s=\sqrt{3q}$, $m=q+s+1$ and $m'=q-s+1$, so $mm'=q^2-q+1$. By \cite[Table~8.43]{BHRD13}, $X$ has a subgroup $m{:}6$, the normalizer of a cyclic subgroup of order $m$, and we choose $T$ to be this cyclic subgroup. As $m$ is odd and $m \equiv 1 \; (3)$, it is prime to $6$, so $|T|$ is prime to $p$. The other maximal subgroups are the subfield subgroups ${}^2G_2(q_0)$ and groups of order dividing $6q^3(q^2-1)$ or $6m'$. We have $(m,q^2-1)=1$, since $q^2-q+1$ is congruent to $1$ modulo $q-1$ and to $3$ modulo $q+1$, and $(m,m')=1$, since $m'-m=-2s$ is twice a power of $3$. So $m$ divides the order of none of the groups of the second kind. Let $q=q_0^\ell$ with $\ell$ an odd prime. Since $q_0^2-1$ divides $q^2-1$, we have $(m,q_0^2-1)=1$. As $|{}^2G_2(q_0)|=q_0^3(q_0^2-1)(q_0^2-q_0+1)$, if $m$ divided~it, then $m$ would divide $q_0^2-q_0+1<q\le m$, which is impossible.

\emph{Exceptional groups.} For $G_2(q)$, let $\epsilon=\pm1$ with $q \equiv \epsilon \; (4)$ if $q$ is odd, $\epsilon=-1$ if $q$ is even, and $n=3$ if $\epsilon=1$, $n=6$ if $\epsilon=-1$. We choose $T$ to be a Singer subgroup of $\sl{3}{q}$ ($\epsilon=1$) or of $\mr{SU}_3(q)$ ($\epsilon=-1$), both in $G_2(q)$. It is cyclic of order $\Phi_n(q)=q^2+\epsilon q+1$, which is odd, prime to $p$, and divisible by a ppd $r$ of $q^n-1$. By \cite[Tables~8.30, 8.41, 8.42]{BHRD13}, the argument for maximal subgroups of order not bounded independently of $q$ in the paragraph on groups with a primitive prime divisor (with $e=n$), and Table~\ref{tab:bounded}, every maximal overgroup of $T$ other than $\sl{3}{q}{:}2$ or $\mr{SU}_3(q){:}2$ has index divisible by $4$ (for instance, ${}^2G_2(q)$ with $q=3^e$, $e$ odd, has index divisible by~$8$), or is a subfield subgroup $G_2(q_0)$ with $q=q_0^k$, $k$ prime. Suppose that $T \le G_2(q_0)$. Then $|T|=\Phi_n(q_0^k)$ is divisible by $\Phi_{nk}(q_0)$, hence by a ppd $r'$ of $q_0^{nk}-1$; it exists, since $(q_0,nk)=(2,6)$ would force $n=3$, $k=2$ and $q=4$, but $q$ even forces $n=6$. As $r'$ divides $|G_2(q_0)|=q_0^6(q_0^2-1)(q_0^6-1)$, $nk$ divides $6$, so $n=3$, $k=2$ and $\epsilon=1$. In particular, $q$ is odd. For ${}^3D_4(q)$, \cite[Table~8.51]{BHRD13} lists the normalizer $(q^4-q^2+1).4$ of a cyclic subgroup of order $\Phi_{12}(q)=q^4-q^2+1$, which is odd and prime to $p$; we choose $T$ to be this cyclic subgroup. By the orders in Table~8.51, the normalizer is the only maximal subgroup of order divisible by a ppd of $q^{12}-1$.

\emph{Maximal subgroups of bounded order.} For the groups with a ppd and for $G_2(q)$, the maximal subgroups in \cite{BHRD13} of order bounded independently of $q$ are listed in Table~\ref{tab:bounded}. For $q$ odd, an absolute lower bound for $v_2(|X|)$ and the exact value of $v_2(|M|)$ give $v_2([X:M]) \ge 2$, except in the rows of the table not marked (a); there, either $v_2([X:M]) \ge 2$ for the $q$ for which $M$ occurs, or $M$ does not contain $T$, as explained in the caption. For $q$ even, such $M$ occur only for $q \in \{2,4\}$, where we compute $v_2([X:M])$.

\emph{The rows marked $M_0$ in Table~\ref{tab:overgroups}.} Let $I$ be an admissible subgroup with $T \le I \le M$. Here $M_0=M'$ has index $2$ in $M$ and contains $T$. For $J=I \cap M_0$, $[M_0:J]=[IM_0:I]$ divides $[X:I]$, so $4 \nmid [M_0:J]$ by~\ref{C1}. Every maximal overgroup of $T$ in $M_0$ has index divisible by $4$: by the treatment of $\Omega_9(q)$, $\psl{3}{q}$ and $\mr{PSU}_3(q)$ above, and, for $\Omega^-_6(q)$ (in which $T$ is a Singer subgroup), by \cite[Main Theorem]{be00}: apart from $2{\cdot}\psl{3}{4}<\Omega^-_6(3)$, which occurs only for $\Omega_7(3) \in \mathscr{E}_1$, the only such overgroup is of type $\mathrm{GU}_3(q)$ in class $\mathcal{C}_3$, of index $q^3(q-1)(q^2+1)$, with $v_2=a+1 \ge 2$. So $J=M_0$, that is, $M_0 \nrm I$. But $M_0$ has a nonabelian composition factor that is not $\mr{A}_6$ or $\mr{A}_7$, contradicting~\ref{C3}.

Hence no overgroup of $T$ is admissible, and Proposition~\ref{p:tori} follows from (T1)--(T3).

\subsection{The groups in Proposition~\ref{p:evencross}}\label{a:A4}
Let $X \in \mathscr{L} \setminus (\mathscr{E}_1 \cup \mathscr{P})$, other than $\psl{2}{q}$ with $q$ even and ${}^2B_2(q)$. By the proof of Proposition~\ref{p:evencross}, $r \neq p$ and $r$ is odd. Lemma~\ref{l:dimbound} gives
\begin{equation}\label{eq:dimbound}
e(X) \le \alpha_2(X)\log_r|X|. \tag{$\ast$}
\end{equation}
We show that \eqref{eq:dimbound} fails, except for $23$ groups, which we treat individually. 

\emph{The general bound.} Table~\ref{tab:ineq} lists the families of groups that remain after Proposition~\ref{p:oddcross}. For $p$ odd, these are the groups in $\mathscr{E}_2$. For each family, let $f(q)$ be the lower bound for $e(X)$ in the third column of the table. It is taken from \cite[Table~5.3.A]{kllieb90}, including the small exceptions listed there. The fourth column gives an upper bound $\alpha_2$ for $\alpha_2(X)$ that does not depend on $q$, from \cite{gs03}. For $\psl{2}{q}$, $\alpha_2(X) \le 3$ \cite[Lemma~3.1]{gs03}. For the other classical groups of dimension~$n$, $\alpha_2(X) \le n$, except that the transvections of $\mr{PSp}_{2m}(q)$ with $q$ even give $2m+1$ \cite[Theorem~4.1]{gs03}. For $G_2$ and ${}^3D_4$, of untwisted rank $\ell=2$ and $4$, $\alpha_2(X) \le \ell+3$ \cite[Theorem~5.1]{gs03}. The fifth column gives the dimension $d$ of the corresponding simple algebraic group, for example $n^2-1$ for $\mathrm{SL}_n$. Then $|X|<q^d$. As $r \ge 3$, the inequality~\eqref{eq:dimbound} implies
\[
f(q) \le \alpha_2\, d \log_3 q.
\]
In each row, $f(q)/q$ is increasing, and $q/\ln q$ is increasing for $q>e$, so $f(q)/\ln q$ is increasing for $q \ge 4$. Let $q_0$ be the smallest admissible $q$ with $f(q) > \alpha_2 d \log_3 q$, given in the sixth column. Then $f(q) > \alpha_2 d \log_3 q$ for all admissible $q \ge q_0$, and \eqref{eq:dimbound} fails for these $q$.

\emph{Small $q$.} For the admissible $q<q_0$, we compared $e(X)$ with $\alpha_2(X)\log_r|X|$ directly. The column ``excluded'' lists the $q$ for which \eqref{eq:dimbound} holds, but $X$ is not simple, is alternating, or lies in $\mathscr{E}_1$. These groups were eliminated before. The column ``$q<q_0$'' lists the remaining $q$ for which \eqref{eq:dimbound} holds. This gives $23$ groups.

\emph{The remaining groups.} Let $X$ be one of these $23$ groups. By the proof of Proposition~\ref{p:tori}, $r$ divides $|T|$ for each subgroup $T$ of $X$ in Table~\ref{tab:overgroups}. Let $N$ be the number of subgroups $Q$ of index $2$ in a Sylow $2$-subgroup of $X$, as in Lemma~\ref{l:dimbound}. By \ref{C1}, every point of $\Omega$ is fixed by one of these subgroups $Q$, and the fixed points of $Q$ form a coset of $\Cen{\Lambda}{Q}$. Hence Lemma~\ref{l:counting}(b) with $Y=X$ gives
\begin{equation}\label{eq:exactcount}
|\Lambda| \le \sum_Q |\Cen{\Lambda}{Q}|, \tag{$\ast\ast$}
\end{equation}
where $Q$ runs over these $N$ subgroups. For each prime $r$ as above and each nontrivial irreducible $\F_rX$-module $\Lambda$, we showed that \eqref{eq:exactcount} fails, in one of two ways. The Brauer character $\psi$ of $\Lambda$ is the sum of the $d$ Galois conjugates of a nontrivial irreducible $r$-Brauer character $\varphi$, each once, where $\F_{r^d}$ is generated by the values of $\varphi$.

(1) \emph{Involution count.} Each $Q$ contains an involution $t$, and $\Cen{\Lambda}{Q} \le \Cen{\Lambda}{t}$. Here $[\Lambda:\Cen{\Lambda}{t}]=r^{\dim[\Lambda,t]}$ and $\dim[\Lambda,t]=(\psi(1)-\psi(t))/2$ (see the proof of Proposition~\ref{p:PSL35}), so $\dim[\Lambda,t] \ge b$, where $b$ is the minimum of $(\mu(1)-\mu(t))/2$ over the nontrivial irreducible $r$-Brauer characters $\mu$ of $X$ and the involutions $t \in X$. Hence the right side of \eqref{eq:exactcount} is at most $N\,r^{\dim\Lambda-b}$, and \eqref{eq:exactcount} fails if $r^b>N$, that is, if $b > \lfloor \log_r N \rfloor$. We took $b$ from the Brauer character tables in the character table library. Five groups have no such tables there: $\mr{PSU}_4(4)$, $\psl{7}{2}$, $\psl{8}{2}$, $\mr{PSU}_7(2)$ and $\mr{PSU}_8(2)$. For them, we used $b \ge e(X)/\alpha_2(X)$. This holds since $X$ is generated by $\alpha(t)$ conjugates of $t$ and $\Cen{W}{X}=0$ for a module $W$ affording $\mu$, so that $\dim W \le \alpha(t)\dim[W,t]$. These values are marked $\dagger$ in Table~\ref{tab:ineq}. For $N$, we used the bound $N<|X|$. Where this does not suffice, we computed $N$ in GAP. Table~\ref{tab:ineq} lists $b$ and $\lfloor \log_r N \rfloor$.

(2) \emph{Exact count.} Where (1) does not suffice, we evaluated \eqref{eq:exactcount} directly: as $\dim\Lambda=d\varphi(1)$ and $\dim\Cen{\Lambda}{Q}=d\,[\varphi|_Q,1_Q]$, it reads $r^{d\varphi(1)}\le\sum_Q r^{d[\varphi|_Q,1_Q]}$. We checked this for every $\varphi$, summing over representatives of the conjugacy classes of the subgroups~$Q$, weighted by the class sizes.

Every pair $(X,r)$ is eliminated by the involution count, except $(\psl{2}{17},3)$ and $(\psl{8}{2},r)$ with $r \in \{3,5\}$. The exact count eliminates the first pair. For the last, let $X=\psl{8}{2}$ with $r \in \{3,5\}$, and let $s \in X$ have order $127$. Then $s$ is an $r'$-element, so it fixes a point by Lemma~\ref{l:affine}(b). In GAP, the only maximal subgroups of $X$ with order divisible by $127$ have shape $2^7{:}\psl{7}{2}$, and the only such maximal subgroup of $\psl{7}{2}$ is $127{:}7$. Hence, an admissible overgroup of $s$ either maps onto $\psl{7}{2}$, contradicting \ref{C3}, or maps into $127{:}7$ and has index divisible by $[\psl{7}{2}:127{:}7]$ with $2$-part $2^{21}$, contradicting~\ref{C1}.

\newgeometry{top=0.5in,bottom=0.55in,left=0.45in,right=0.45in}
\begin{landscape}
{\fontsize{9}{10.5}\selectfont\captionindent=0pt\setlength{\tabcolsep}{3pt}\renewcommand{\arraystretch}{0.85}\setlength{\LTcapwidth}{\textwidth}\setlength{\LTleft}{-6pt}\setlength{\LTright}{-6pt}
\begin{longtable}{@{}l l >{\raggedright\arraybackslash}p{4.0cm} >{\raggedright\arraybackslash}p{3.7cm} >{\raggedright\arraybackslash}p{2.5cm} l l l@{}}
\caption{The subgroups $\til{T}$ and their maximal overgroups $\til{M}$ in the proof of Proposition~\ref{p:tori}. Here, $a=v_2(q-1)$, $b=v_2(q+1)$; ${*}$ is an extension as in \cite{BHRD13}. Case (a): $v_2([X:M]) \ge 2$, so no subgroup of $M$ is admissible by~\ref{C1}. Case (b): $v_2([X:M])=1$ and $M$ has nonabelian Sylow $2$-subgroups, which excludes the admissible subgroups by~\ref{C2}. Case $M_0$: $M$ has a normal subgroup $M_0$ of index $2$ containing $T$; see Appendix~\ref{a:tori}. The $v_2$ columns are computed as in Table~\ref{tab:parabolic}.}\label{tab:overgroups}\\
$X$ & $\til{T}$ & $\til{M}$ & conditions & \cite{BHRD13} & $v_2([X:M])$ ($q$ odd) & $v_2([X:M])$ ($q$ even) & case \\ \hline
\endfirsthead
$X$ & $\til{T}$ & $\til{M}$ & conditions & \cite{BHRD13} & $v_2([X:M])$ ($q$ odd) & $v_2([X:M])$ ($q$ even) & case \\ \hline
\endhead
$\psl{3}{q}$ & Singer cycle & $(q^2+q+1){:}3$ & $q \ne 4$ & 8.3 & $v_2(\Phi_{1}^{2}\Phi_{2}) \ge 3$ & $v_2(q^{3})$ & (a) \\
$\psl{4}{q}$ & Singer cycle & $\mathrm{SL}_2(q^2).(q+1).2$ &  & 8.8 & $v_2(\Phi_{1}^{2}/2) = 2a-1$ & $v_2(q^{4}/2)$ & (a); (b) if $a=1$ \\
$\psl{5}{q}$ & Singer cycle & $\tfrac{q^5-1}{q-1}{:}5$ &  & 8.18 & $v_2(\Phi_{1}^{4}\Phi_{2}^{2}\Phi_{4}) \ge 7$ & $v_2(q^{10})$ & (a) \\
$\psl{6}{q}$ & Singer cycle & $\mathrm{SL}_3(q^2).(q+1).2$ &  & 8.24 & $v_2(\Phi_{1}^{3}/2) \ge 2$ & $v_2(q^{9}/2)$ & (a) \\
 &  & $\mathrm{SL}_2(q^3).(q^2+q+1).3$ &  & 8.24 & $v_2(\Phi_{1}^{4}\Phi_{2}^{2}\Phi_{4}) \ge 7$ & $v_2(q^{12})$ & (a) \\
$\psl{7}{q}$ & Singer cycle & $\tfrac{q^7-1}{q-1}{:}7$ &  & 8.35 & $v_2(\Phi_{1}^{6}\Phi_{2}^{3}\Phi_{4}) \ge 10$ & $v_2(q^{21})$ & (a) \\
$\psl{8}{q}$ & Singer cycle & ${*}.\mathrm{SL}_4(q^2).{*}$ &  & 8.44 & $v_2(\Phi_{1}^{4}/2) \ge 3$ & $v_2(q^{16}/2)$ & (a) \\
$\mr{PSU}_3(q)$ & Singer cycle & $(q^2-q+1){:}3$ & $q \ne 3,5$ & 8.5 & $v_2(\Phi_{1}\Phi_{2}^{2}) \ge 3$ & $v_2(q^{3})$ & (a) \\
$\mr{PSU}_5(q)$ & Singer cycle & $\tfrac{q^5+1}{q+1}{:}5$ & $q \ge 3$ & 8.20 & $v_2(\Phi_{1}^{2}\Phi_{2}^{4}\Phi_{4}) \ge 7$ & $v_2(q^{10})$ & (a) \\
$\mr{PSU}_7(q)$ & Singer cycle & $\tfrac{q^7+1}{q+1}{:}7$ &  & 8.37 & $v_2(\Phi_{1}^{3}\Phi_{2}^{6}\Phi_{4}) \ge 10$ & $v_2(q^{21})$ & (a) \\
$\mr{PSp}_4(q)$ & Singer cycle & $\mathrm{Sp}_2(q^2){:}2$ & $q \ne 2$ & 8.12, 8.14 & $v_2(\Phi_{1}\Phi_{2}/2) = a+b-1$ & $v_2(q^{2}/2)$ & (a) \\
 &  & $\mathrm{SO}^-_4(q)$ & $q$ even, $q \ne 2$ & 8.14 & -- & $v_2(q^{2}/2)$ & (a) \\
$\mr{PSp}_6(q)$ & Singer cycle & $\mathrm{Sp}_2(q^3){:}3$ &  & 8.28 & $v_2(\Phi_{1}^{2}\Phi_{2}^{2}\Phi_{4}) \ge 5$ & $v_2(q^{6})$ & (a) \\
 &  & $\mathrm{GU}_3(q).2$ & $q$ odd & 8.28 & $v_2(\Phi_{1}^{2}\Phi_{4}/2) \ge 2$ & -- & (a) \\
 &  & $\mathrm{SO}^-_6(q)$ & $q$ even & 8.28 & -- & $v_2(q^{3}/2)$ & (a) \\
$\mr{PSp}_8(q)$ & Singer cycle & $\mathrm{Sp}_4(q^2){:}2$ &  & 8.48 & $v_2(\Phi_{1}^{2}\Phi_{2}^{2}/2) \ge 3$ & $v_2(q^{8}/2)$ & (a) \\
 &  & $\mathrm{SO}^-_8(q)$ & $q$ even & 8.48 & -- & $v_2(q^{4}/2)$ & (a) \\
$\mr{P\Omega}^-_8(q)$ & Singer cycle & $\Omega^-_4(q^2).2$ &  & 8.52 & $v_2(\Phi_{1}^{2}\Phi_{2}^{2}/2) \ge 3$ & $v_2(q^{8}/2)$ & (a) \\
$\mr{P\Omega}^-_{10}(q)$ & Singer cycle & ${*}.\mathrm{SU}_5(q).{*}$ &  & 8.68 & $v_2(\Phi_{1}^{2}\Phi_{4}\Phi_{8}) \ge 4$ & $v_2(q^{10})$ & (a) \\
$\mr{PSU}_4(q)$ & Singer cycle of $\mathrm{SU}_3(q)$ & $\mathrm{GU}_3(q)$ &  & 8.10 & $v_2(\Phi_{1}\Phi_{4}) \ge 2$ & $v_2(q^{3})$ & (a) \\
$\mr{PSU}_6(q)$ & Singer cycle of $\mathrm{SU}_5(q)$ & $\mathrm{GU}_5(q)$ &  & 8.26 & $v_2(\Phi_{1}) = a$ & $v_2(q^{5})$ & (a); (b) if $a=1$ \\
$\mr{PSU}_8(q)$ & Singer cycle of $\mathrm{SU}_7(q)$ & $\mathrm{GU}_7(q)$ &  & 8.46 & $v_2(\Phi_{1}\Phi_{4}\Phi_{8}) \ge 3$ & $v_2(q^{7})$ & (a) \\
$\Omega_7(q)$ & Singer cycle of $\Omega^-_6(q)$ & $\Omega^-_6(q).2$ &  & 8.39 & $v_2(\Phi_{1}/2) = a-1$ & -- & $M_0$ \\
 &  & $G_2(q)$ &  & 8.40 & $v_2(\Phi_{1}\Phi_{2}\Phi_{4}/2) \ge 2$ & -- & (a) \\
$\Omega_9(q)$ & Singer cycle of $\Omega^-_8(q)$ & $\Omega^-_8(q).2$ &  & 8.58 & $v_2(\Phi_{1}\Phi_{2}\Phi_{4}/2) \ge 2$ & -- & (a) \\
$\mr{P\Omega}^+_{10}(q)$ & Singer cycle of $\Omega^-_8(q)$ & $(\Omega^-_2(q)\times\Omega^-_8(q)).2^{(q-1,2)}$ &  & 8.66 & $v_2(\Phi_{1}^{2}\Phi_{4}/2) \ge 2$ & $v_2(q^{8}/2)$ & (a) \\
 &  & $\Omega_9(q).2$ & $q$ odd & 8.66 & $v_2(\Phi_{1}/2) = a-1$ & -- & $M_0$ \\
 &  & $\mathrm{Sp}_8(q)$ & $q$ even & 8.66 & -- & $v_2(q^{4})$ & (a) \\
 &  & $\Omega_5(q^2).2$ & $q \equiv 3\ (4)$ & 8.66 & $v_2(\Phi_{1}^{3}\Phi_{2}^{2}/2) \ge 4$ & -- & (a) \\
 &  & $2\times\Omega_5(q^2).2$ & $q \equiv 1\ (4)$ & 8.66 & $v_2(\Phi_{1}^{3}\Phi_{2}^{2}/4) \ge 3$ & -- & (a) \\
$\mr{P\Omega}^+_8(q)$ & $C^2_{(q^2+1)/(2,q+1)}$ & $\Omega^-_4(q)^2.[2(q-1,2)].\mathrm{S}_2$ &  & 8.50 & $v_2(\Phi_{1}^{2}\Phi_{2}^{2}/4) \ge 2$ & $v_2(q^{8}/4)$ & (a) \\
 &  & $\Omega^+_4(q^2).[4]$ &  & 8.50 & $v_2(\Phi_{1}^{2}\Phi_{2}^{2}/4) \ge 2$ & $v_2(q^{8}/4)$ & (a) \\
$G_2(q)$ & order $q^2+q+1$ & $\mathrm{SL}_3(q){:}2$ & $q \equiv 1\ (4)$ & 8.41/8.42 & $v_2(\Phi_{2}/2) = b-1$ & -- & $M_0$ \\
 &  & $G_2(q_0)$ & $q=q_0^2$ & 8.41/8.42 & $v_2(\Phi_{4}(q_0)^{2}) \ge 2$ & -- & (a) \\
 & order $q^2-q+1$  & $\mathrm{SU}_3(q){:}2$ & $q \equiv 3\ (4)$ or $q \ge 4$ even & 8.30, 8.41/8.42 & $v_2(\Phi_{1}/2) = a-1$ & $v_2(q^{3}/2)$ & $M_0$; (a) for $q$ even \\
${}^3D_4(q)$ & order $q^4-q^2+1$ & $(q^4-q^2+1).4$ &  & 8.51 & $v_2(\Phi_{1}^{2}\Phi_{2}^{2}/4) \ge 2$ & $v_2(q^{12}/4)$ & (a) \\
$\psl{2}{q}$ & $C_{q+1}$ & $D_{2(q+1)}$ & $q \ge 8$ even & 8.1 & -- & $v_2(q/2)$ & (a) \\
 & $D_{2(q-1)}$ & $D_{2(q-1)}$ & $q \ge 8$ even, $\til{M}=\til{T}$ & 8.1 & -- & $v_2(q/2)$ & (a) \\
 & $C_{q+1}$ & $Q_{2(q+1)}$ & $q \equiv 1\ (8)$ & 8.1/8.2 & $v_2(\Phi_{1}/2) = a-1$ & -- & (a) \\
 & $C_{q-1}$ & $Q_{2(q-1)}$ & $q \equiv 7\ (8)$ & 8.1/8.2 & $v_2(\Phi_{2}/2) = b-1$ & -- & (a) \\
 &  & $E_q{:}(q-1)$ & $q \equiv 7\ (8)$ & 8.1/8.2 & $v_2(\Phi_{2}) = b$ & -- & (a) \\
${}^2B_2(q)$ & order $q \pm \sqrt{2q}+1$ & $(q\pm\sqrt{2q}+1){:}4$ &  & 8.16 & -- & $v_2(q^{2}/4)$ & (a) \\
${}^2G_2(q)$ & order $q+\sqrt{3q}+1$ & $(q+\sqrt{3q}+1){:}6$ &  & 8.43 & $v_2(\Phi_{1}\Phi_{2}/2) = 2$ & -- & (a) \\
\end{longtable}}
\end{landscape}
\restoregeometry

\begin{table}[p]
\sbox0{\scriptsize\renewcommand{\arraystretch}{1.05}\setlength{\tabcolsep}{3pt}%
\begin{tabular}[t]{@{}l l c l l@{}}
$\til{M}$ & $q$ & $v_2(|M|)$ & $v_2([X:M])$ & \\ \hline
\multicolumn{5}{@{}l}{$\mr{PSU}_4(q)$: $v_2(|X|)\ge 7$; $r\ge 7$} \\[1pt]
\quad $(4\circ 2^{1+4}){}^{\cdot}\mr{S}_6$ & $p\equiv 7\ (8)$ & 8 & $=2a+3b-9\ge 2$ & (i) \\
\quad $(4\circ 2^{1+4}).\mr{A}_6$ & $p\equiv 3\ (8)$ & 7 & $\ge 0$ & (ii) \\
\quad $d\circ 2{\cdot}\mr{A}_7$ & $p$ & 3 & $\ge 4$ & (a) \\
\quad $d\circ 2{\cdot}\mr{U}_4(2)$ & $p$ & 6 & $\ge 1$ & (ii) \\
\multicolumn{5}{@{}l}{$\mr{PSU}_6(q)$: $v_2(|X|)\ge 11$; $r\ge 11$} \\[1pt]
\quad $d\circ 2{\cdot}\mr{L}_2(11)$ & $p$ & 2 & $\ge 9$ & (a) \\
\quad $6{\cdot}\mr{A}_7$ & $p$ & 3 & $\ge 8$ & (a) \\
\quad $6{\cdot}\mr{L}_3(4){\cdot}2_1^-$ & $p$ & 7 & $\ge 4$ & (a) \\
\quad $3{\cdot}\mr{M}_{22}$ & $2$ & 7 & $=8$ & (a) \\
\quad $3_1{\cdot}\mr{U}_4(3){:}2_2$ & $2$ & 8 & $=7$ & (a) \\
\quad $6_1{\cdot}\mr{U}_4(3)$ & $p$ & 7 & $\ge 4$ & (a) \\
\quad $6_1{\cdot}\mr{U}_4(3){\cdot}2_2^-$ & $p$ & 8 & $\ge 3$ & (a) \\
\multicolumn{5}{@{}l}{$\mr{PSU}_8(q)$: $v_2(|X|)\ge 17$; $r\ge 29$} \\[1pt]
\quad $(d\circ 2^{1+6}){}^{\cdot}\mr{Sp}_6(2)$ & $p$ & 15 & $\ge 2$ & (a) \\
\quad $d\circ 4_1{\cdot}\mr{L}_3(4)$ & $p$ & 6 & $\ge 11$ & (a) \\
\quad $8\circ 4_1{\cdot}\mr{L}_3(4).2_3$ & $p$ & 7 & $\ge 10$ & (a) \\
\multicolumn{5}{@{}l}{$\Omega_7(q)$: $v_2(|X|)\ge 9$; $r\ge 7$} \\[1pt]
\quad $2^6{:}\mr{A}_7$ & $p\equiv\pm3\ (8)$ & 9 & $\ge 0$ & (iii) \\
\quad $2^6{:}\mr{S}_7$ & $p\equiv\pm1\ (8)$ & 10 & $=3a+3b-10\ge 2$ & (i) \\
\quad $\mr{Sp}_6(2)$ & $p$ & 9 & $\ge 0$ & (iii) \\
\multicolumn{5}{@{}l}{$\mr{P\Omega}^+_8(q)$: $v_2(|X|)\ge 12$; $r^2\mid|T|$, $r\ge 5$} \\[1pt]
\quad $2^7{}^{\cdot}\mr{S}_8$, $2_+^{1+6}{}^{\cdot}\mr{S}_8$ & $p\equiv\pm1\ (8)$ & 13 & $=4a+4b-13\ge 3$ & (i) \\
\quad $2{\cdot}\Omega^+_8(2)$ & $p$ & 12 & $\ge 0$ & (iv) \\
\quad $2{\cdot}\mr{Sz}(8)$ & $5$ & 6 & $\ge 6$ & (a) \\
\quad $\mr{A}_9$ & $2$ & 6 & $=6$ & (a) \\
\quad $2\times\mr{A}_{10}$, $2{\cdot}\mr{A}_{10}$ & $5$ & 7 & $\ge 5$ & (a) \\
\end{tabular}\hspace{1.2em}%
\begin{tabular}[t]{@{}l l c l l@{}}
$\til{M}$ & $q$ & $v_2(|M|)$ & $v_2([X:M])$ & \\ \hline
\multicolumn{5}{@{}l}{$\Omega_9(q)$: $v_2(|X|)\ge 14$; $r\ge 17$} \\[1pt]
\quad $2^8{:}\mr{A}_9$ & $p\equiv\pm3\ (8)$ & 14 & $\ge 0$ & (ii) \\
\quad $2^8{:}\mr{S}_9$ & $p\equiv\pm1\ (8)$ & 15 & $=4a+4b-13\ge 3$ & (i) \\
\quad $\mr{L}_2(8)$ & $p$, $p^3$ & 3 & $\ge 11$ & (a) \\
\quad $\mr{L}_2(17)$ & $p$, $p^2$ & 4 & $\ge 10$ & (a) \\
\quad $\mr{A}_{10}$ & $p$ & 7 & $\ge 7$ & (a) \\
\quad $\mr{S}_{10}$ & $p$ & 8 & $\ge 6$ & (a) \\
\quad $\mr{S}_{11}$ & $11$ & 8 & $\ge 6$ & (a) \\
\multicolumn{5}{@{}l}{$\mr{P\Omega}^+_{10}(q)$: $v_2(|X|)\ge 15$; $r\ge 17$} \\[1pt]
\quad $2^9{:}\mr{A}_{10}$ & $p\equiv 5\ (8)$ & 15 & $\ge 0$ & (ii) \\
\quad $2^9{}^{\cdot}\mr{S}_{10}$ & $p\equiv 1\ (8)$ & 16 & $=5a+4b-15\ge 4$ & (i) \\
\quad $d\times\mr{L}_2(11)$ & $p$ & 2 & $\ge 13$ & (a) \\
\quad $d\times\mr{A}_{11}$ & $p$ & 7 & $\ge 8$ & (a) \\
\quad $\mr{A}_{12}$ & $3$ & 9 & $\ge 6$ & (a) \\
\multicolumn{5}{@{}l}{$G_2(q)$: $v_2(|X|)\ge 6$; $r\ge 7$} \\[1pt]
\quad $2^3{}^{\cdot}\mr{L}_3(2)$ & $p$ & 6 & $\ge 0$ & (iii) \\
\quad $\mr{L}_2(13)$ & $p$, $p^2$ & 2 & $\ge 4$ & (a) \\
\quad $\mr{L}_2(13)$ & $4$ & 2 & $=10$ & (a) \\
\quad $\mr{L}_2(8)$ & $p$, $p^3$ & 3 & $\ge 3$ & (a) \\
\quad $\mr{U}_3(3){:}2$ & $p$ & 6 & $\ge 0$ & (iii) \\
\quad $\mr{J}_1$ & $11$ & 3 & $\ge 3$ & (a) \\
\quad $\mr{J}_2$ & $4$ & 7 & $=5$ & (a) \\
\end{tabular}}%
\makebox[\textwidth][c]{\usebox0}
\makebox[\textwidth][c]{\begin{minipage}{\wd0}\captionindent=0pt
\caption{The maximal subgroups $\til{M}$ of bounded order (not novelties) in \cite{BHRD13} of the groups $X \notin \mathscr{E}_1$ with a ppd $r$ in Appendix~\ref{a:tori} and of $G_2(q)$. The second column gives $q$; here $p$ is an odd prime. The heading of each block gives a lower bound for $v_2(|X|)$ that holds for all odd $q$, with equality for $q \equiv 5 \; (8)$. For $q$ odd, the fourth column gives this bound minus $v_2(|M|)$, which is a lower bound for $v_2([X:M])$, or the exact value of $v_2([X:M])$ in terms of $a=v_2(q-1)$ and $b=v_2(q+1)$. For $q$ even, it gives $v_2([X:M])$. Last column: (a) the value is at least $2$; (i) the exact value is at least $2$, since $M$ occurs only for $p \equiv \pm 1 \; (8)$; (ii) all prime divisors of $|M|$ are less than $r$ (at most $5$ for $\mr{PSU}_4(q)$, and $7$ otherwise); (iii) the elements of odd order of $M$ have order at most $15$ (computed in GAP), whereas $T$ contains an element of order $\Phi_6$, or of order $\Phi_3$ for $G_2(q)$ with $\epsilon=1$, which is at least $21$; (iv) for $p>3$, $|T|=((p^2+1)/2)^2$ does not divide $|M|=2^{12}\cdot3^5\cdot5^2\cdot7$: the odd prime divisors of $p^2+1$ are $\equiv 1 \; (4)$, so this would force $(p^2+1)/2=5$, that is, $p=3$, and $\mr{P\Omega}^+_8(3) \in \mathscr{E}_1$.}\label{tab:bounded}
\end{minipage}}
\end{table}
\clearpage

\newgeometry{top=0.5in,bottom=0.55in,left=0.45in,right=0.45in}
\begin{landscape}
{\footnotesize\setlength{\tabcolsep}{3pt}\renewcommand{\arraystretch}{0.85}
\centering
\begin{tabular}{@{}l l l c c c c c r r c c l@{}}
$X$ & $q$ & $e(X) \ge$ & $\alpha_2$ & $d$ & $q_0$ & excluded & $q<q_0$ & $r$ & $b$ & $\lfloor\log_r N\rfloor$ & bound for $N$ & test \\ \hline\noalign{\vskip 3pt}
$\psl{2}{q}$ & $q \equiv 1\ (8)$ & $(q-1)/2$ & 3 & 3 & 73 & 9 & 17 & 3 & $4$ & 5 & computed & (2) \\
 &  &  &  &  &  &  & 25 & 13 & $6$ & 3 & $|X|$ & (1) \\
 &  &  &  &  &  &  & 41 & 3 & $10$ & 9 & $|X|$ & (1) \\
 &  &  &  &  &  &  &  & 7 & $10$ & 5 & $|X|$ & (1) \\
 &  &  &  &  &  &  & 49 & 5 & $12$ & 6 & $|X|$ & (1) \\[2.5pt]
$\psl{3}{q}$ & $q \equiv 1\ (4)$ & $q^{2}-1$ & 3 & 8 & 9 &  & 5 & 31 & $12$ & 3 & $|X|$ & (1) \\[2.5pt]
$\mr{PSU}_3(q)$ & $q \equiv 1\ (4)$ & $q(q^{2}-1)/(q+1)$ & 3 & 8 & 9 & 5 &  & -- &  &  &  &  \\[2.5pt]
$\psl{3}{q}$ & $q \text{ even}$ & $q^{2}-1$ & 3 & 8 & 8 & 4 & 2 & 7 & $2$ & 1 & computed & (1) \\[2.5pt]
$\psl{4}{q}$ & $q \text{ even}$ & $q^{3}-1$ & 4 & 15 & 8 & 2 & 4 & 5 & $32$ & 12 & $|X|$ & (1) \\
 &  &  &  &  &  &  &  & 17 & $32$ & 7 & $|X|$ & (1) \\[2.5pt]
$\psl{5}{q}$ & $q \text{ even}$ & $q^{4}-1$ & 5 & 24 & 4 &  & 2 & 31 & $8$ & 4 & $|X|$ & (1) \\[2.5pt]
$\psl{6}{q}$ & $q \text{ even}$ & $q^{5}-1$ & 6 & 35 & 4 &  & 2 & 3 & $16$ & 15 & computed & (1) \\
 &  &  &  &  &  &  &  & 7 & $16$ & 12 & $|X|$ & (1) \\[2.5pt]
$\psl{7}{q}$ & $q \text{ even}$ & $q^{6}-1$ & 7 & 48 & 4 &  & 2 & 127 & $9^{\dagger}$ & 6 & $|X|$ & (1) \\[2.5pt]
$\psl{8}{q}$ & $q \text{ even}$ & $q^{7}-1$ & 8 & 63 & 4 &  & 2 & 17 & $16^{\dagger}$ & 15 & $|X|$ & (1) \\
 &  &  &  &  &  &  &  & 3 & $16^{\dagger}$ & 25 & computed & (3) \\
 &  &  &  &  &  &  &  & 5 & $16^{\dagger}$ & 17 & computed & (3) \\[2.5pt]
$\mr{PSU}_3(q)$ & $q \text{ even}$ & $q(q^{2}-1)/(q+1)$ & 3 & 8 & 8 & 2 & 4 & 13 & $8$ & 4 & $|X|$ & (1) \\[2.5pt]
$\mr{PSU}_4(q)$ & $q \text{ even}$ & $(q^{4}-1)/(q+1)$ & 4 & 15 & 8 & 2 & 4 & 13 & $13^{\dagger}$ & 8 & $|X|$ & (1) \\[2.5pt]
$\mr{PSU}_5(q)$ & $q \text{ even}$ & $q(q^{4}-1)/(q+1)$ & 5 & 24 & 4 & 2 &  & -- &  &  &  &  \\[2.5pt]
$\mr{PSU}_6(q)$ & $q \text{ even}$ & $(q^{6}-1)/(q+1)$ & 6 & 35 & 4 &  & 2 & 11 & $8$ & 6 & computed & (1) \\[2.5pt]
$\mr{PSU}_7(q)$ & $q \text{ even}$ & $q(q^{6}-1)/(q+1)$ & 7 & 48 & 4 &  & 2 & 43 & $6^{\dagger}$ & 5 & computed & (1) \\[2.5pt]
$\mr{PSU}_8(q)$ & $q \text{ even}$ & $(q^{8}-1)/(q+1)$ & 8 & 63 & 4 &  & 2 & 43 & $11^{\dagger}$ & 6 & computed & (1) \\[2.5pt]
$\mr{PSp}_4(q)$ & $q \text{ even}$ & $q(q-1)^{2}/2$ & 5 & 10 & 8 & 2 & 4 & 17 & $8$ & 4 & $|X|$ & (1) \\[2.5pt]
$\mr{PSp}_6(q)$ & $q \text{ even}$ & $q^{2}(q^{2}-1)(q-1)/2$ & 7 & 21 & 4 & 2 &  & -- &  &  &  &  \\[2.5pt]
$\mr{PSp}_8(q)$ & $q \text{ even}$ & $q^{3}(q^{3}-1)(q-1)/2$ & 9 & 36 & 4 & 2 &  & -- &  &  &  &  \\[2.5pt]
$\mr{P\Omega}^-_{8}(q)$ & $q \text{ even}$ & $(q^{3}+1)(q^{2}-1)$ & 8 & 28 & 4 &  & 2 & 17 & $12$ & 6 & $|X|$ & (1) \\[2.5pt]
$\mr{P\Omega}^-_{10}(q)$ & $q \text{ even}$ & $(q^{4}+1)(q^{3}-1)$ & 10 & 45 & 4 &  & 2 & 3 & $56$ & 28 & $|X|$ & (1) \\
 &  &  &  &  &  &  &  & 11 & $56$ & 12 & $|X|$ & (1) \\[2.5pt]
$\mr{P\Omega}^+_{8}(q)$ & $q \text{ even}$ & $(q^{3}-1)(q^{2}+1)$ & 8 & 28 & 4 &  & 2 & 5 & $12$ & 11 & $|X|$ & (1) \\[2.5pt]
$\mr{P\Omega}^+_{10}(q)$ & $q \text{ even}$ & $(q^{4}-1)(q^{3}+1)$ & 10 & 45 & 4 &  & 2 & 17 & $56$ & 10 & $|X|$ & (1) \\[2.5pt]
$G_2(q)$ & $q \text{ even}$ & $q(q^2-1)$ & 5 & 14 & 8 & 2 & 4 & 13 & $30$ & 7 & $|X|$ & (1) \\[2.5pt]
${}^3D_4(q)$ & $q \text{ even}$ & $q^3(q^2-1)$ & 7 & 28 & 4 &  & 2 & 13 & $12$ & 7 & $|X|$ & (1) \\[2.5pt]
\end{tabular}
\captionof{table}{The inequality of Lemma~\ref{l:dimbound} for the groups in Proposition~\ref{p:evencross}, and the pairs $(X,r)$ in its proof for the exceptional $q<q_0$. Here $f(q)$ is the lower bound for $e(X)$ in the third column, and $q_0$ is the smallest admissible $q$ with $f(q) > \alpha_2 d \log_3 q$; this inequality then holds for all admissible $q \ge q_0$. The column ``excluded'' lists the $q<q_0$ for which $X$ is not simple, is alternating, or lies in $\mathscr{E}_1$, so that it was eliminated before. For $\mr{P\Omega}^+_{2m}(q)$ with $q=2$, $e(X)=q^{m-2}(q^{m-1}-1)$, except that $e(\mr{P\Omega}^+_8(2))=8$. Here $b^\dagger$ is a lower bound $\lceil e(X)/\alpha_2(X)\rceil$, and ``computed'' in the column for $N$ means that $N$ was computed exactly in GAP. The test (1) is the involution count, which eliminates the pair since $b>\lfloor\log_r N\rfloor$, that is, $r^b>N$; (2) is the exact count, in which \eqref{eq:exactcount} fails for every module; and (3) is the argument with the elements of order $127$ in Appendix~\ref{a:A4}.}\label{tab:ineq}}
\end{landscape}
\restoregeometry
\clearpage



\begin{thebibliography}{10}

\bibitem{onlineatlas}
R.~Abbott, J.~N. Bray, S.~Linton, S.~Nickerson, S.~P. Norton, R.~A. Parker, I.~Suleiman,
  J.~Tripp, P.~Walsh, and R.~A. Wilson, \emph{Atlas of Finite Group
  Representations -- Version 3},
  \url{https://brauer.maths.qmul.ac.uk/Atlas/v3/}, Accessed: 2026-05-06.

\bibitem{be00}
\'A.~Bereczky, \emph{Maximal overgroups of {S}inger elements in classical
  groups}, J. Algebra \textbf{234} (2000), no.~1, 187--206.

\bibitem{br56}
R.~Brauer, \emph{Number theoretical investigations on groups of finite order},
  Proceedings of the International Symposium on Algebraic Number Theory, Tokyo
  and Nikko, 1955 (Tokyo), Science Council of Japan, 1956, pp.~55--62.

\bibitem{BHRD13}
J.~N. Bray, D.~F. Holt, and C.~M. Roney-Dougal, \emph{The maximal subgroups of
  the low-dimensional finite classical groups}, London Mathematical Society
  Lecture Note Series, vol. 407, Cambridge University Press, Cambridge, 2013,
  with a foreword by Martin Liebeck.

\bibitem{ctbllib}
T.~Breuer, \emph{{The GAP Character Table Library, Version 1.3.11}}, GAP
  package, \url{https://www.math.rwth-aachen.de/~Thomas.Breuer/ctbllib/}, 2025.

\bibitem{ca93}
R.~Carter, \emph{Finite groups of {L}ie type: Conjugacy classes and complex
  characters}, Wiley, 1993.

\bibitem{atlas85}
J.~H. Conway, R.~T. Curtis, S.~P. Norton, R.~A. Parker, and R.~A. Wilson,
  \emph{Atlas of finite groups}, Oxford University Press, Eynsham, 1985.

\bibitem{coss25}
J.~P. Cossey, M.~L. Lewis, A.~A.~Schaeffer Fry, and H.~P. Tong-Viet,
  \emph{Sylow subgroups and the number of irreducible characters of degrees
  divisible by a prime $p$}, Bull. Lond. Math. Soc. \textbf{58} (2026), no.~7,
  Paper No. e70428, 27 pp.

\bibitem{cr23}
D.~A. Craven, \emph{The maximal subgroups of the exceptional groups ${F}_4(q)$,
  ${E}_6(q)$ and ${}^2{E}_6(q)$ and related almost simple groups}, Invent.
  Math. \textbf{234} (2023), no.~2, 637--719.

\bibitem{dm91}
F.~Digne and J.~Michel, \emph{Representations of finite groups of {L}ie type},
  London Mathematical Society Student Texts, Cambridge University Press, 1991.

\bibitem{dornhoff}
L.~L. Dornhoff, \emph{Group representation theory, part {A}: Ordinary
  representation theory}, Pure and Applied Mathematics, vol.~7, Marcel Dekker,
  New York, 1971.

\bibitem{GAP4}
The GAP~Group, \emph{{GAP -- Groups, Algorithms, and Programming, Version
  4.15.1}}, 2025, \url{https://www.gap-system.org}.

\bibitem{gm20}
M.~Geck and G.~Malle, \emph{The character theory of finite groups of {L}ie
  type: A guided tour}, Cambridge Studies in Advanced Mathematics, Cambridge
  University Press, 2020.

\bibitem{gw84}
D.~Gluck and T.~R. Wolf, \emph{Brauer's height conjecture for $p$-solvable
  groups}, Trans. Amer. Math. Soc. \textbf{282} (1984), no.~1, 137--152.

\bibitem{go80}
D.~Gorenstein, \emph{Finite groups}, Chelsea Publishing Company, New York,
  N.Y., 1980.

\bibitem{gls3}
D.~Gorenstein, R.~Lyons, and R.~Solomon, \emph{The classification of the finite
  simple groups. {N}umber 3}, Mathematical Surveys and Monographs, vol.~40,
  American Mathematical Society, Providence, RI, 1998.

\bibitem{gs03}
R.~M. Guralnick and J.~Saxl, \emph{Generation of finite almost simple groups by
  conjugates}, J. Algebra \textbf{268} (2003), no.~2, 519--571.

\bibitem{hi89}
R.~J. Higgs, \emph{Projective characters of degree one and the
  inflation-restriction sequence}, J. Austral. Math. Soc. Ser. A \textbf{46}
  (1989), no.~2, 272--280.

\bibitem{hi98}
R.~J. Higgs, \emph{Projective characters of odd degree}, Comm. Algebra
  \textbf{26} (1998), no.~10, 3133--3140.

\bibitem{hh09}
F.~Himstedt and {S.-c.} Huang, \emph{Character table of a {B}orel subgroup of
  the {R}ee groups ${}^2{F}_4(q^2)$}, LMS J. Comput. Math. \textbf{12} (2009),
  1--53.

\bibitem{hu92}
P.~N. Hoffman and J.~F. Humphreys, \emph{Projective representations of the
  symmetric groups, {Q}-functions and shifted tableaux}, Oxford Mathematical
  Monographs, Oxford University Press, 1992.

\bibitem{hu67}
B.~Huppert, \emph{Finite groups {I}}, Grundlehren der mathematischen
  Wissenschaften, vol. 364, Springer, Cham, 2025, translated from the 1967
  German edition by Christopher A. Schroeder.

\bibitem{is76}
I.~M. Isaacs, \emph{Character theory of finite groups}, AMS Chelsea Publishing,
  Providence, 2006, reprint of the 1976 original.

\bibitem{is08}
I.~M. Isaacs, \emph{Finite group theory}, American Mathematical Society,
  Providence, Rhode Island, 2008.

\bibitem{km13}
R.~Kessar and G.~Malle, \emph{Quasi-isolated blocks and {B}rauer's height zero
  conjecture}, Ann. of Math. (2) \textbf{178} (2013), no.~1, 321--384.

\bibitem{kllieb90}
P.~B. Kleidman and M.~W. Liebeck, \emph{The subgroup structure of the finite
  classical groups}, London Mathematical Society Lecture Note Series, Cambridge
  University Press, 1990.

\bibitem{ls74}
V.~Landazuri and G.~M. Seitz, \emph{On the minimal degrees of projective
  representations of the finite {C}hevalley groups}, J. Algebra \textbf{32}
  (1974), 418--443.

\bibitem{Le07}
M.~L. Lewis, \emph{{Generalizing a theorem of Huppert and Manz}}, J. Algebra
  Appl. \textbf{6} (2007), no.~4, 687--695.

\bibitem{lb}
F.~L{\"u}beck, \emph{Elements of order 2 and 3 in exceptional groups of {L}ie
  type}, Available at
  \url{http://www.math.rwth-aachen.de/~Frank.Luebeck/chev/23elts.html}.

\bibitem{mnsft24}
G.~Malle, G.~Navarro, A.~A.~Schaeffer Fry, and P.~H. Tiep, \emph{Brauer's
  height zero conjecture}, Ann. of Math. (2) \textbf{200} (2024), no.~2,
  557--608.

\bibitem{mt11}
G.~Malle and D.~Testerman, \emph{Linear algebraic groups and finite groups of
  {L}ie type}, Cambridge Studies in Advanced Mathematics, Cambridge University
  Press, 2011.

\bibitem{mo04}
A.~Moret{\'o}, \emph{Heights of characters and defect groups}, Finite Groups
  2003, Walter de Gruyter, Berlin, 2004, pp.~267--273.

\bibitem{mo06}
A.~Moret{\'o}, \emph{{An answer to a question of Isaacs on character degree
  graphs}}, Adv. Math. \textbf{201} (2006), no.~1, 90--101.

\bibitem{mo08}
A.~Moret{\'o} and P.~H. Tiep, \emph{Prime divisors of character degrees}, J. Group
  Theory \textbf{11} (2008), no.~3, 341--356.

\bibitem{Na18}
G.~Navarro, \emph{Character theory and the {M}c{K}ay conjecture}, Cambridge
  Studies in Advanced Mathematics, Cambridge University Press, 2018.

\bibitem{na17}
G.~Navarro and N.~Rizo, \emph{Certain irreducible characters over a normal
  subgroup}, J. Group Theory \textbf{20} (2017), no.~4, 621--635.

\bibitem{ns14}
G.~Navarro and B.~Sp{\"a}th, \emph{On {B}rauer's height zero conjecture}, J.
  Eur. Math. Soc. (JEMS) \textbf{16} (2014), no.~4, 695--747.

\bibitem{na12}
G.~Navarro and P.~H. Tiep, \emph{Brauer's height zero conjecture for the
  2-blocks of maximal defect}, J. Reine Angew. Math. \textbf{669} (2012),
  225--247.

\bibitem{na13}
G.~Navarro and P.~H. Tiep, \emph{Characters of relative $p'$-degree over normal
  subgroups}, Ann. of Math. (2) \textbf{178} (2013), no.~3, 1135--1171.

\bibitem{se73}
G.~M. Seitz, \emph{Flag-transitive subgroups of {C}hevalley groups}, Ann. of
  Math. (2) \textbf{97} (1973), 27--56.

\bibitem{sz93}
G.~M. Seitz and A.~E. Zalesskii, \emph{On the minimal degrees of projective
  representations of the finite {C}hevalley groups, {II}}, J. Algebra
  \textbf{158} (1993), no.~1, 233--243.

\bibitem{tu13}
A.~Turull, \emph{{The strengthened Alperin--McKay conjecture for $p$-solvable
  groups}}, J. Algebra \textbf{394} (2013), 79--91.

\bibitem{tu17}
A.~Turull, \emph{{Endoisomorphisms and character triple isomorphisms}}, J.
  Algebra \textbf{474} (2017), 466--504.

\bibitem{atlasrep}
R.~A. Wilson, R.~A. Parker, S.~Nickerson, J.~N. Bray, and T.~Breuer,
  \emph{{AtlasRep: A GAP Interface to the Atlas of Group Representations,
  Version 2.1.6}}, GAP package,
  \url{https://www.math.rwth-aachen.de/~Thomas.Breuer/atlasrep}, 2022.

\bibitem{zs92}
K.~Zsigmondy, \emph{{Zur Theorie der Potenzreste}}, Monatsh. Math. Phys.
  \textbf{3} (1892), 265--284.

\end{thebibliography}
\end{document}